\documentclass[11pt,a4paper]{amsart}
\usepackage[T1]{fontenc}
\usepackage{lmodern}
\usepackage[utf8]{inputenc}
\usepackage[english]{babel}
\usepackage[margin=2.5cm]{geometry}
\usepackage{amsmath,amssymb,mathtools}
\usepackage{microtype}
\usepackage{booktabs,longtable,array}
\usepackage{enumitem}
\usepackage{graphicx}
\usepackage[dvipsnames]{xcolor}
\usepackage{tikz}
\usetikzlibrary{arrows.meta,decorations.markings}
\usepackage[hidelinks]{hyperref}
\usepackage{url}

\newtheorem{thm}{Theorem}[section]
\newtheorem{prop}[thm]{Proposition}
\newtheorem{lem}[thm]{Lemma}
\newtheorem{cor}[thm]{Corollary}
\theoremstyle{definition}
\newtheorem{defn}[thm]{Definition}
\newtheorem{example}[thm]{Example}
\newtheorem{question}[thm]{Question}
\theoremstyle{remark}
\newtheorem{rem}[thm]{Remark}
\numberwithin{equation}{section}
\newcommand{\tcn}{\operatorname{tcn}}
\newcommand{\Cr}{\operatorname{Cr}}
\newcommand{\sgn}{\operatorname{sgn}}

\newcommand{\Z}{\mathbb Z}

\newcommand{\eps}{\varepsilon}

\newcommand{\cable}{C}
\newcommand{\floor}[1]{\left\lfloor #1\right\rfloor}
\setlist[enumerate]{label=\textup{(\roman*)},leftmargin=*,itemsep=3pt}
\author{Daniele Celoria}
\author{Finn Thompson}

\title[Signed torus crossing numbers]{Signed torus crossing numbers}
\date{}

\begin{document}
\begin{abstract}
We introduce the signed torus crossing numbers $\tcn_+(K)$ and $\tcn_-(K)$ of a knot $K$. These are defined as the minimal numbers of crossings among toroidal diagrams of $K$ whose crossings are all positive or all negative, respectively. We show that both invariants are finite and establish basic bounds in terms of classical invariants. We completely classify knots with $\tcn_\pm \le 1$ and combine concordance invariants with Conway and Jones polynomials to obstruct all positive/negative two-crossing diagrams. As an application, we tabulate bounds on $\tcn_\pm$ for all prime knots with at most eight crossings, determine those satisfying $\min\{\tcn_+, \tcn_-\} \le 2$, and characterise $4_1$ in terms of $\tcn$ and amphichirality.
\end{abstract}
\maketitle
\enlargethispage{2pt}

\section{Introduction}

Knots are studied both through the surfaces they bound and through the
surfaces on which they can be represented. Here we study a class of knot diagrams on
the standard Heegaard torus of $S^3$.
The starting point for this note is an observation arising from work with grid diagrams and their relation to braids (see \textit{e.g.}~\cite{NG-THURSTON}). Namely, it is possible to place them on a torus in such a way that all crossings have the same sign. This immediately leads to the main definition below. 

First, let us set up some notation. Consider the standard genus-one Heegaard splitting of $S^3$
\[
 S^3=V_0\cup_T V_1.
\]
Thus $V_0, V_1$ are solid tori and $T$ is an unknotted torus. Fix a product neighbourhood
$N(T)\cong T\times[-1,1]$. A \emph{toroidal diagram} of a link $L\subset S^3$ is a regular
projection to $T$ of a representative of $L$ isotoped into $N(T)$, equipped with over/under information. The set of crossings of a (toroidal) diagram $D$ of a link $L$ will be denoted by $\Cr(D)$. 

\begin{defn}\label{def:tcn}
For an oriented link $L$ and $\eps\in\{\pm1\}$, define the positive/negative torus crossing number as
\[
 \tcn_\eps(L)=\min\{\#\Cr(D):D\text{ represents }L\text{ on }T,
 \ \sgn(c)=\eps\text{ for every }c\in\Cr(D)\}.
\]
\end{defn}
We remark that \textit{e.g.}~$\tcn_+$ is \emph{not} the minimum number of positive crossings in
an arbitrary toroidal diagram containing crossings of both signs. 

At first glance it is not clear if such quantities are even well-defined. We will prove that this is the case in Section~\ref{sec:grid}. For knots the invariant does not depend on the orientation.
For links one can either fix the component orientations, or explicitly minimise over
all choices of them. For simplicity in what follows we will restrict to knots.\\

After proving some simple properties of these invariants, such as finiteness (Lemma~\ref{lem:finite}), we give a complete characterisation of knots with values $\le 1$ (Proposition~\ref{prop:basic} and Corollary~\ref{cor:oneclassification}). 

We give some simple upper bounds using grid diagrams and `absorption' of a twist-region, and lower bounds from genus-one bridge number and tunnel number. 
We then combine concordance and polynomial invariants to obstruct two-crossing diagrams (Section~\ref{sec:two}). This determines all prime knots with at
most eight crossings for which either signed value is two
(Theorem~\ref{thm:poly-census}), and gives examples with different positive and negative values. We show the existence of infinitely many chiral knots with equal signed values, and instead characterise $4_1$ as the only amphichiral knot such that both $\tcn_+$ and $\tcn_-$ equal $2$ (Remark~\ref{rem:both-two} and Theorem~\ref{thm:amphichiral-two}). 
We conclude with a table of bounds for all prime knots with fewer than $9$ crossings (Table~\ref{tab:census}).

\subsection*{AI statement:} AI tools were used to assist with code development, the preparation of computational tables, mathematical and bibliographic checking, and language refinement.
The authors take full responsibility for the accuracy of the results, analysis, and final text.


\section{Background and obstructions}\label{sec:grid}

\begin{figure}
\centering
\includegraphics[scale=0.35]{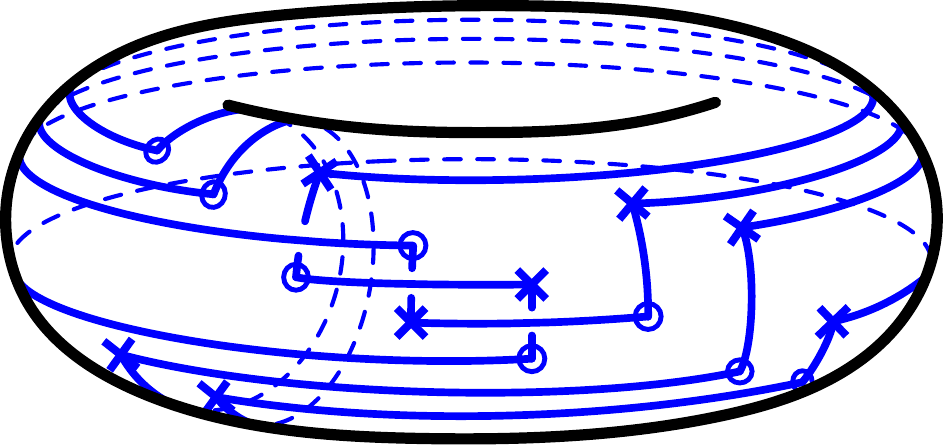}\hspace{1cm}\includegraphics[scale=0.18]{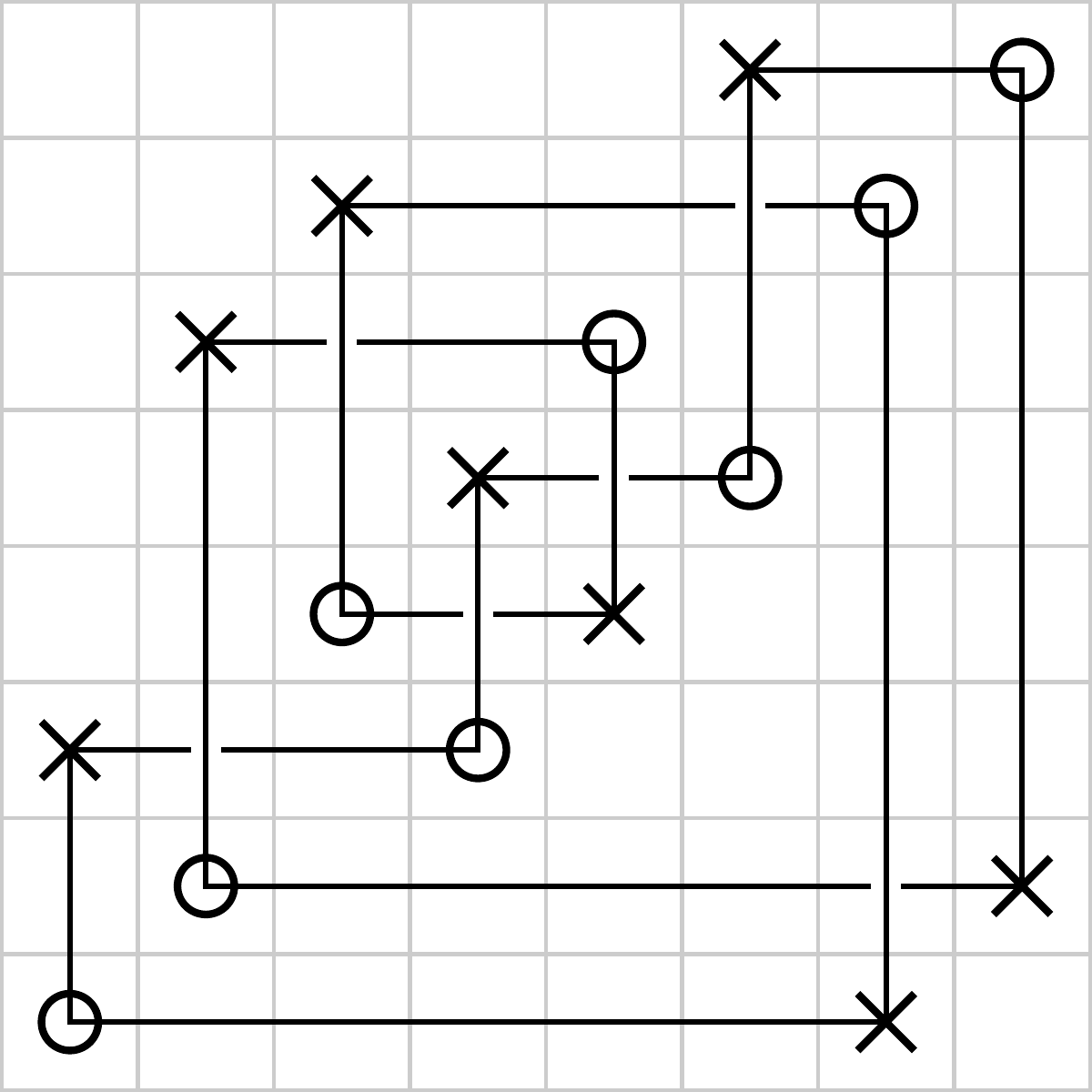}\hspace{1cm}\includegraphics[scale=0.18]{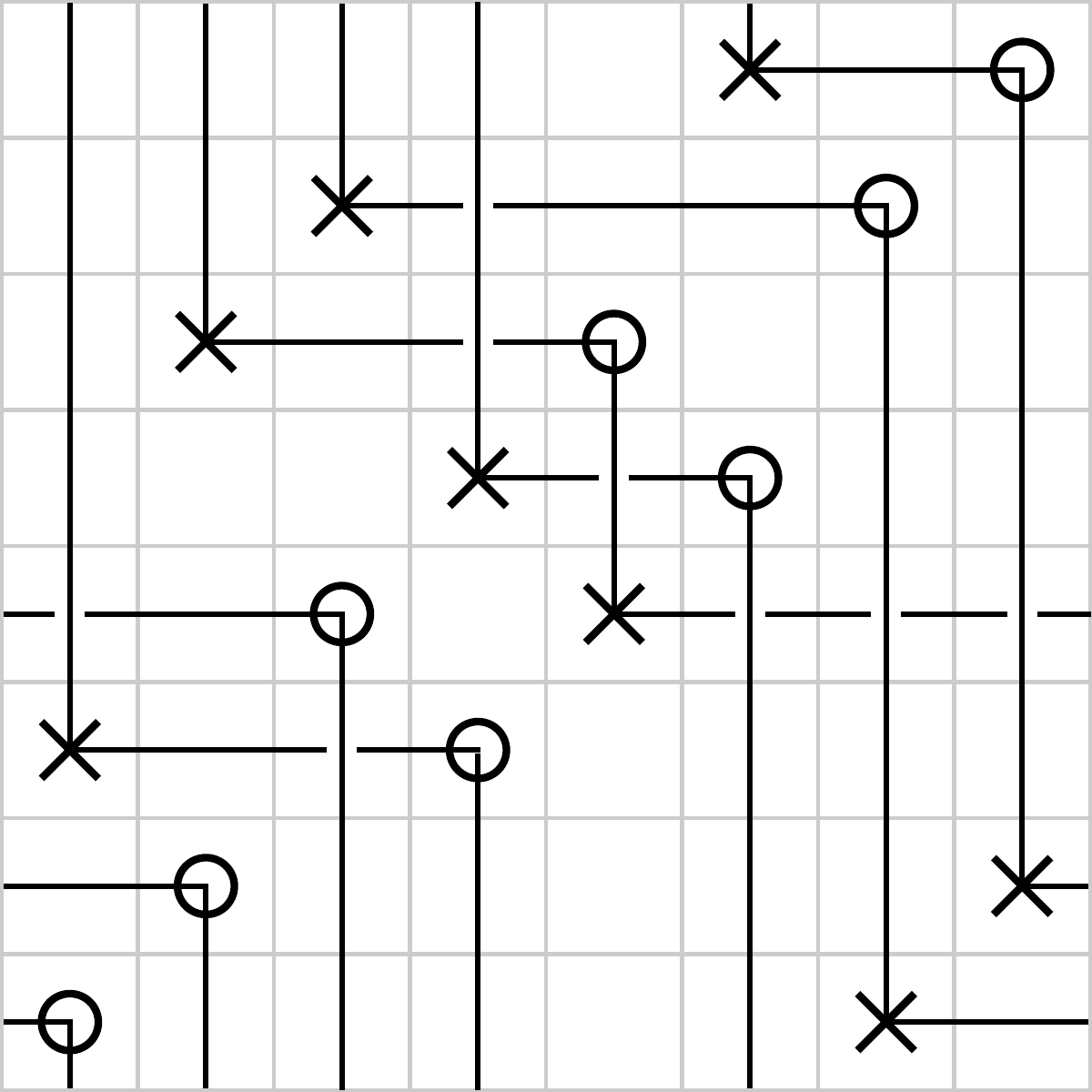}
\caption{Left: a grid diagram visualised on the torus. Centre: a grid diagram of size $8$ representing $6_2$. Right: the same grid diagram, with only positive crossings. }
\label{fig:toroidal}
\end{figure}

We refer to~\cite{NG-THURSTON,GridPyM} for background material on (toroidal)
grid diagrams. For our purposes the following definition, together with Figure~\ref{fig:toroidal}, will be sufficient.
\begin{defn}
An $n\times n$ \emph{toroidal grid diagram} $G$ is a square grid subdivided into
$n^2$ cells, with opposite sides identified, together with $n$ markings of
each type $X$ and $O$, placed at cell centres. Each row and each column contains exactly one marking
of each type, and no cell contains both.
Join $O$ to $X$ horizontally in each row and $X$ to $O$ vertically in each
column, choosing one of the two complementary arcs in each case.
Vertical arcs pass over horizontal arcs. This defines the associated oriented link $L_G$; when it is a knot, we write $K_G$.
\end{defn}
The minimum size of a grid representing $K$ is its \textit{arc index}
$\alpha(K)$~\cite{cromwell}. Relevantly for us, toroidal grid diagrams can also be interpreted as
multi-pointed genus-one Heegaard diagrams for links~\cite{MOS}. The two complementary arc choices in a row or column give isotopic oriented
links in $S^3$. Push the horizontal and vertical arcs slightly into the
`inner' and `outer' solid tori respectively. The two choices in a row or column together form a
meridian of the corresponding solid torus. Isotoping across this
disc replaces the arc by its complement while fixing its endpoints (\textit{cf}.~the right of Figure~\ref{fig:toroidal}). 

\begin{lem}\label{lem:finite}
Every oriented link admits all-positive and all-negative toroidal diagrams.
Consequently, both signed torus crossing numbers are well-defined.
\end{lem}
\begin{proof}
Start with a planar grid representing a link $L$. Connect each $X$ marking to the unique $O$ marking on the same column, and each $O$ marking to the unique $X$ one on its row, routing all vertical arcs upwards and all horizontal arcs to the left, as shown in Figure~\ref{fig:toroidal}. In our crossing-sign convention all crossings are positive. Changing the common direction in exactly one family of arcs produces a grid diagram representing the same oriented link, with only negative crossings.
\end{proof}

We write $\tcn_\eps$ when a sign $\eps\in\{\pm1\}$ is fixed, and use
$\tcn_\pm$ when a statement applies separately to both choices of sign.

\begin{prop}\label{prop:basic}
The $\pm$-torus crossing numbers are knot invariants. They satisfy
\[
 \tcn_+(K)=\tcn_-(\overline K).
\]
In particular, $\tcn_+(K)=\tcn_-(K)$ for an amphichiral knot.
Furthermore,
\[
 \tcn_+(K)=0\quad\Longleftrightarrow\quad
 \tcn_-(K)=0\quad\Longleftrightarrow\quad
 K\text{ is a torus knot or the unknot}.
\]
\end{prop}
\begin{proof}[Proof of Proposition~\ref{prop:basic}]
The set of representatives used in the minimum depends only on the link's ambient
isotopy class. Reflection of $S^3$ reverses crossing signs and can be chosen to map the Heegaard torus $T$ to itself, proving the mirror identity.\\
Finally, if $\tcn_\pm(K) =0$, then $K$ projects to an embedded circle on $T$. This embedded circle represents a (possibly trivial) torus knot. The converse is immediate.
\end{proof}
We will exhibit an infinite family $\{K_n\}$ of non-amphichiral knots such that $\tcn_+(K_n)=\tcn_-(\overline K_n)$ in Remark~\ref{rem:both-two}.

\subsection{Relation to known invariants}

The above grid diagram point of view provides the following fairly loose upper bound; here $Cr(K)$ is the usual crossing number of $K$.

\begin{prop}\label{prop:gridbound}
If $K$ is a prime knot, then
\begin{equation}\label{eq:crossingbound}
 \tcn_+(K)+\tcn_-(K)\leq\floor{\frac{Cr(K)(Cr(K)+2)}2}.
\end{equation}
\end{prop}
\begin{proof}
On a grid of size $n$ representing $K$, consider the four routings in which the horizontal directions are constant
and the vertical directions are constant. Write $c_1^+,c_2^+$ for the
crossing counts of the two all-positive routings, and $c_1^-,c_2^-$ for
those of the two all-negative routings. Each of the $n(n-2)$ positions
without markings lies in the interior of exactly one horizontal arc choice
and exactly one vertical arc choice. Hence
\[
 c_1^++c_2^++c_1^-+c_2^-=n(n-2).
\]
Since all four routings represent $K$,
\[
 \tcn_+(K)+\tcn_-(K)
 \leq \min(c_1^+,c_2^+)+\min(c_1^-,c_2^-)
 \leq \frac{n(n-2)}2.
\]
Likewise, $\min\{\tcn_+(K),\tcn_-(K)\}$ is at most the minimum of the
four counts, hence at most their average $n(n-2)/4$.

Incidentally, this implies that if a knot $K$ admits a grid of size $n$, then
\begin{align}
 \tcn_+(K)+\tcn_-(K)&\leq\floor{\frac{n(n-2)}2},\label{eq:sumgrid}\\
 \min\{\tcn_+(K),\tcn_-(K)\}&\leq\floor{\frac{n(n-2)}4}.\label{eq:mingrid}
\end{align}

Taking $n=\alpha(K)$ gives
\[
 \tcn_+(K)+\tcn_-(K)
 \leq\floor{\frac{\alpha(K)(\alpha(K)-2)}2}.
\]
For a prime knot, Bae--Park's inequality $\alpha(K)\leq Cr(K)+2$~\cite{BP}
then gives~\eqref{eq:crossingbound}.
\end{proof}

A more effective practical strategy is to fix a grid representing a knot $K$ and consider both complementary arcs in each row and column. There are $2^{2n}$ such choices. It suffices to enumerate the $2^n$ row choices and, for each, rejecting a column choice if it creates an opposite-sign crossing. Minimising the resulting crossing count gives a (sometimes optimal, \textit{cf}.~Section~\ref{sec:census}) upper bound on $\tcn_\eps$.

\begin{rem}
It is tempting to use the above strategy with grids on representatives realising $\alpha(K)$. It is however straightforward to show that a minimal grid might not realise the minimal upper bound on $\tcn$, as shown in Figure~\ref{fig:minimal_torus} below:
\begin{figure}[h!]
\centering
\includegraphics[scale=0.25]{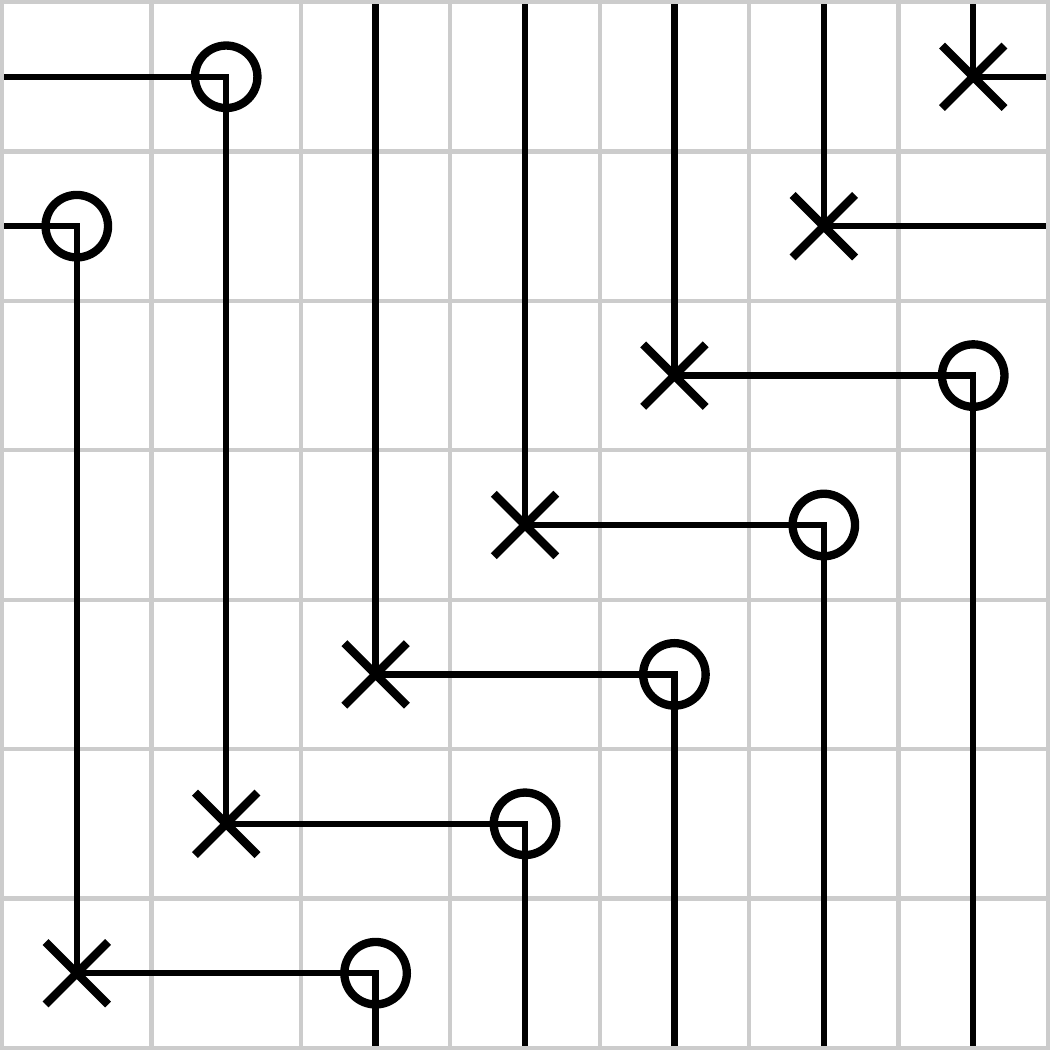}\hspace{1cm}\includegraphics[scale=0.25]{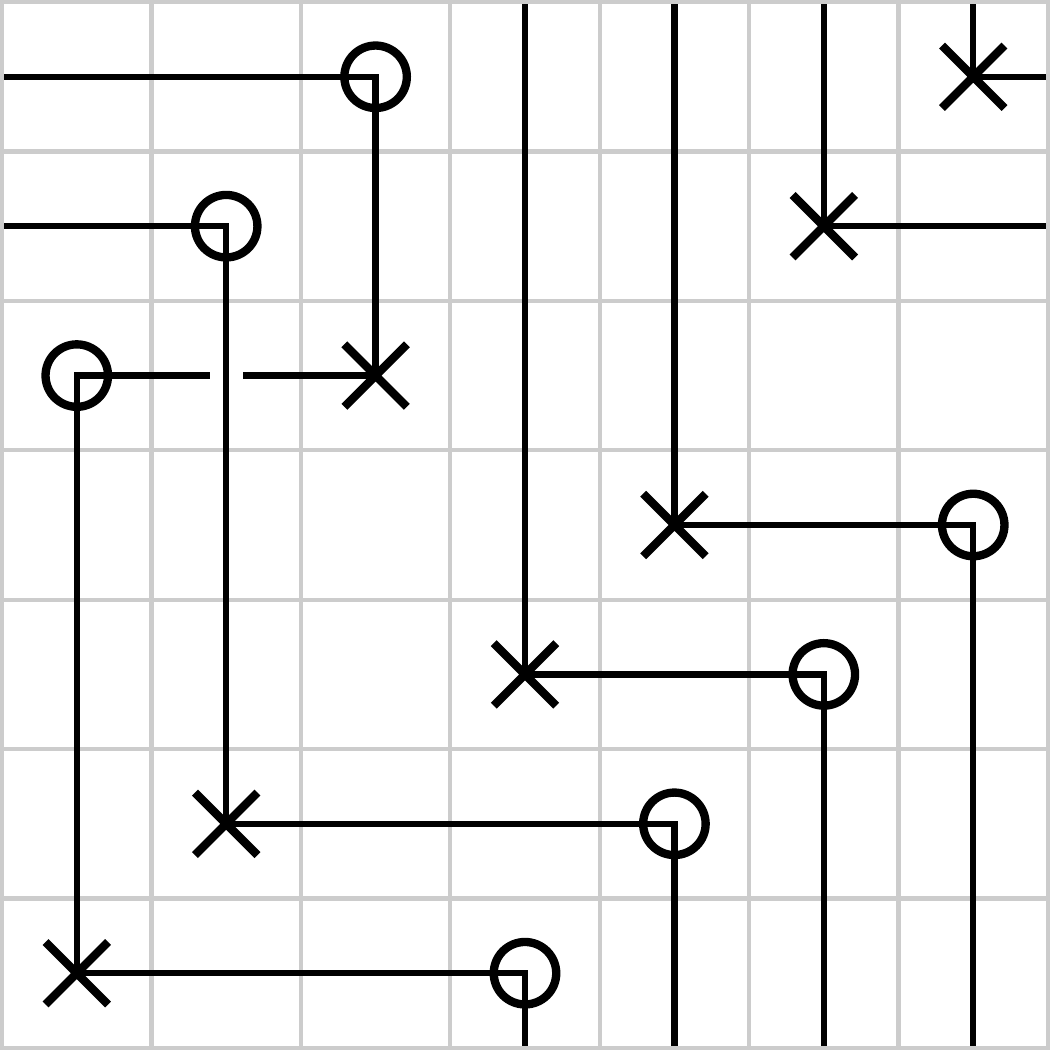}
\caption{Two minimal grids for $5_1$. The one on the right is such that no arc choice gives the (clearly sharp) upper bound of $0$.}
\label{fig:minimal_torus}
\end{figure}
\end{rem}

Let $c(K;\Sigma)$ denote Ozawa's  surface crossing number~\cite{Ozawa}; this is just the minimal crossing number of a projection for $K$ onto the closed and connected surface $\Sigma\subset S^3$. Then clearly,
\begin{equation}\label{eq:unsigned}
 c(K;T)\leq\min\{\tcn_+(K),\tcn_-(K)\}.
\end{equation}
The relevant enumeration of low-crossing projections on the torus by Akimova--Matveev~\cite{AM} will be particularly useful in Section~\ref{sec:two}.\\

Let $b_1(K)$ denote the genus-one bridge number~\cite{Doll}. This is the least integer $b\geq1$ for which $K$ can be isotoped so that
its intersection with each solid torus $V_i$ consists of $b$ simultaneously
boundary-parallel arcs.
We also set $b_1(K)=0$ when $K$ can be isotoped onto $T$, following the convention of~\cite{Owad}.

\begin{prop}\label{prop:elementarylower}
For every knot $K$
\[
 b_1(K)\leq c(K;T).
\]
\end{prop}
\begin{proof}
Let $D$ be a toroidal diagram of $K$ with $c$ crossings.
If $c=0$, then $K$ can be isotoped onto $T$, so $b_1(K)=0$ by convention.
For $c>0$, partition $D$ into maximal overpasses and underpasses.
There are at most $c$ of each. Each collection projects to disjoint embedded
arcs, since any intersection would involve
an undercrossing in an overpass, or conversely. Push the two collections into
opposite solid tori. Their projected arcs give disjoint bridge discs, yielding
a genus-one bridge presentation with at most $c$ bridges. 
\end{proof}

We can use this inequality to show the spectacular  subadditivity failure of $\tcn_\pm$  under connected sum.
\begin{cor}\label{cor:connected-sum}
For $K_n=T(n,n+1)$ and $n\geq5$,
\[
 \tcn_\eps(K_n)=0,\qquad
 \tcn_\eps(K_n\#K_n)\geq n-1.
\]
\end{cor}
\begin{proof}
From~\cite[Section~5]{Doll}, in the form used in
\cite[proof of Theorem~3.3]{Taylor}, we obtain
$b_1(K_n\#K_n)\geq n-1$. 
Then the result follows from Propositions~\ref{prop:elementarylower} and~\ref{prop:basic}.
\end{proof}

Let $t(K)$ denote the tunnel number of $K$, \textit{i.e.}~the minimum number of
pairwise disjoint properly embedded arcs in the exterior
$S^3\setminus\operatorname{int}N(K)$ such that removing an open regular
neighbourhood of their union leaves a handlebody (see \textit{e.g.}~\cite{MSY}).

\begin{thm}[\cite{Ozawa}]\label{thm:ozawa}
Let $F$ be a genus-$g$ Heegaard surface in $S^3$. If $t(K)>g$, then
\[
 c(K;F)\geq 2(t(K)-g)+1.
\]
\end{thm}

\begin{cor}\label{cor:tunnel}
If $t(K)>1$, then
\[
 \tcn_\eps(K)\geq2t(K)-1.
\]
In particular,  $\tcn_\eps(K)\leq2$ implies $t(K)\leq1$.
\end{cor}
\begin{proof}
Set $g=1$ in Theorem~\ref{thm:ozawa} and apply inequality~\eqref{eq:unsigned}.
\end{proof}
The hypothesis $t(K)>1$ can not be dropped since \textit{e.g.}~(nontrivial) torus knots
have tunnel number one but signed torus crossing numbers zero.\\

A (two-strand) \emph{twist region} is a disc containing the tangle
$\sigma_1^m$ for $m \in \Z \setminus \{0\}$.

\begin{prop}\label{prop:absorb}
Let $D$ be an oriented planar diagram of a knot $K$ and $R$ a twist region.
Then there is a toroidal diagram of $K$ whose crossings are
in sign-preserving correspondence with those of $D$ outside $R$. In particular,
if every crossing outside $R$ has sign $\eps$, then
\begin{equation}\label{eq:absorb}
 \tcn_\eps(K)\leq \#\Cr(D)-\#\Cr(R).
\end{equation}
\end{prop}
\begin{proof}
\begin{figure}
\centering
\includegraphics[width=0.5\linewidth]{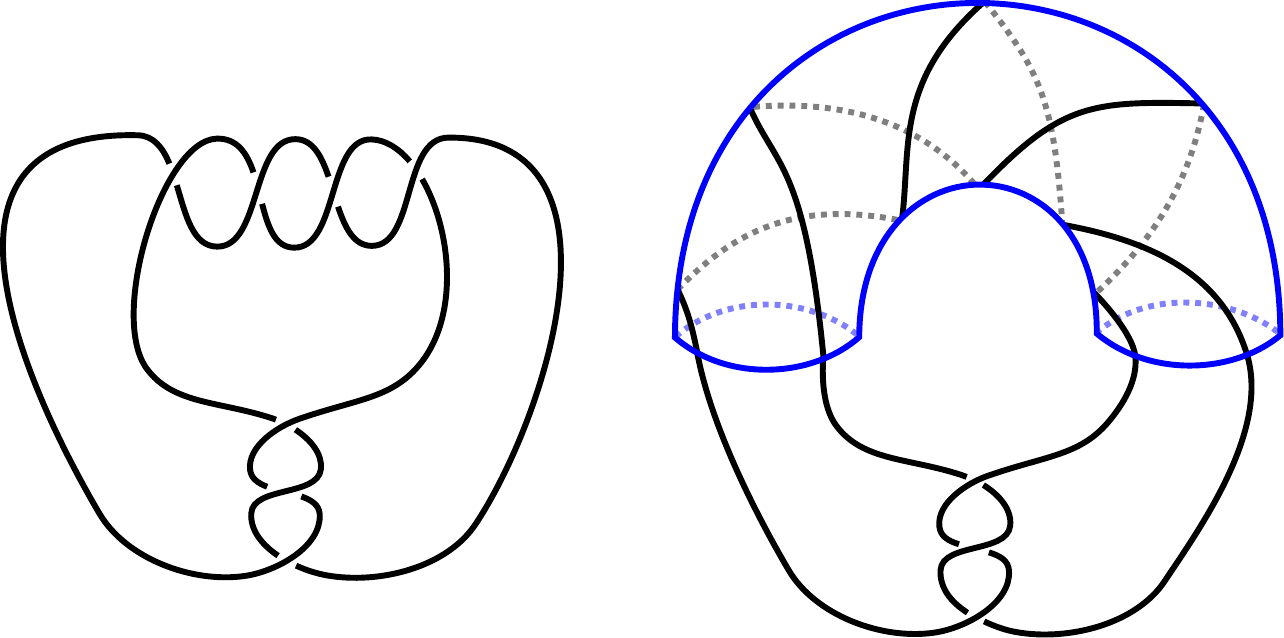}
\caption{Example of absorption of a twist region, with the attached tube drawn in blue.}
\label{fig:absorb}
\end{figure}
Regard the planar diagram as lying on a sphere. In a small ball containing
the twist region, attach a tube along the braid axis, and draw the two strands as
$m$-twisted disjoint helical arcs, as in
Figures~\ref{fig:absorb} and~\ref{fig:absorb_grid}.
\end{proof}

We informally say that the twist region was `absorbed'; note that the same absorption method works more generally for powers of the fractional twist $\delta_r=\sigma_1\cdots\sigma_{r-1}$ in place of the two-strand region. The absorption of a twist region can be applied to grid diagrams also, as in Figure~\ref{fig:absorb_grid}.

\begin{figure}
    \centering
    \includegraphics[scale=0.22]{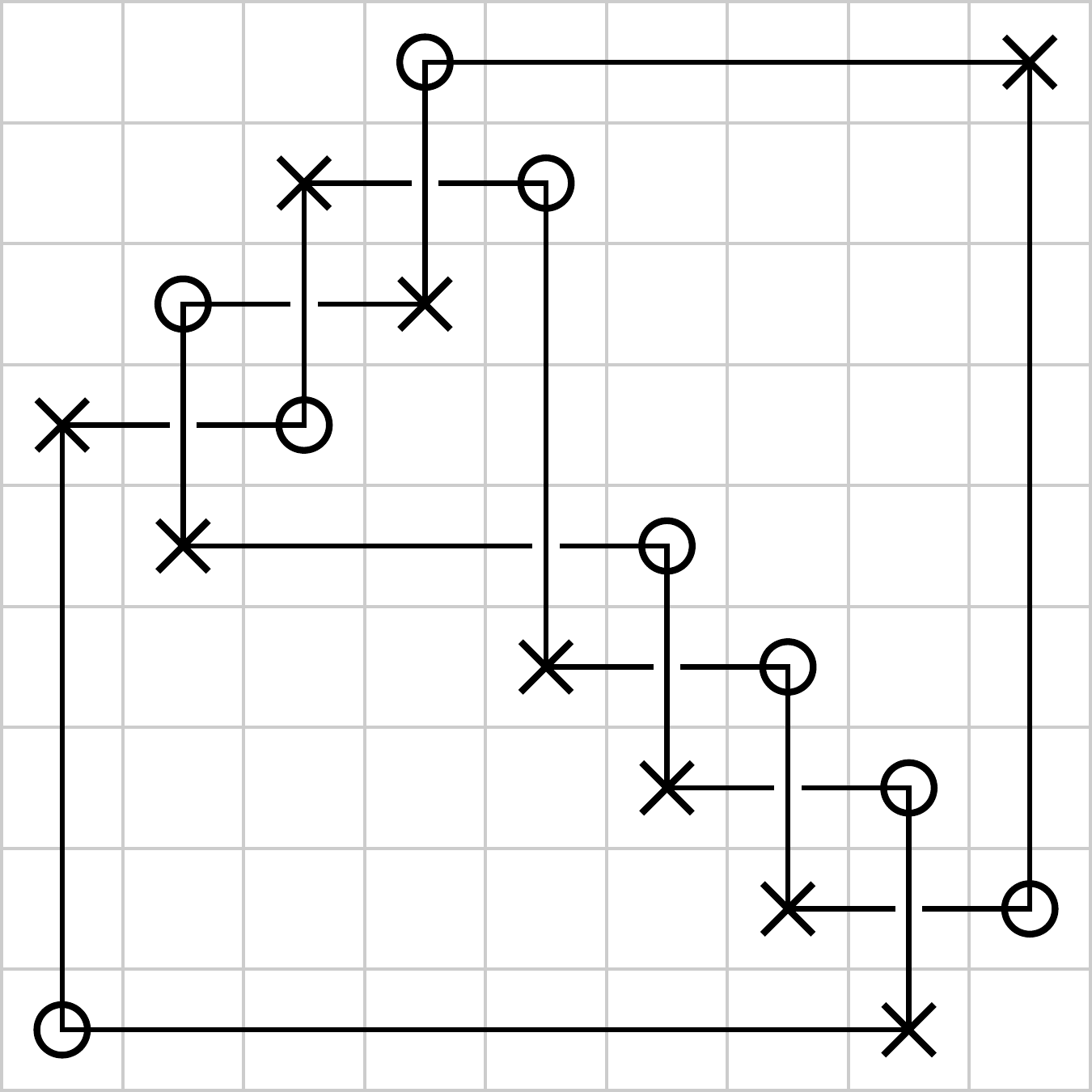}\hspace{1cm} \includegraphics[scale=0.22]{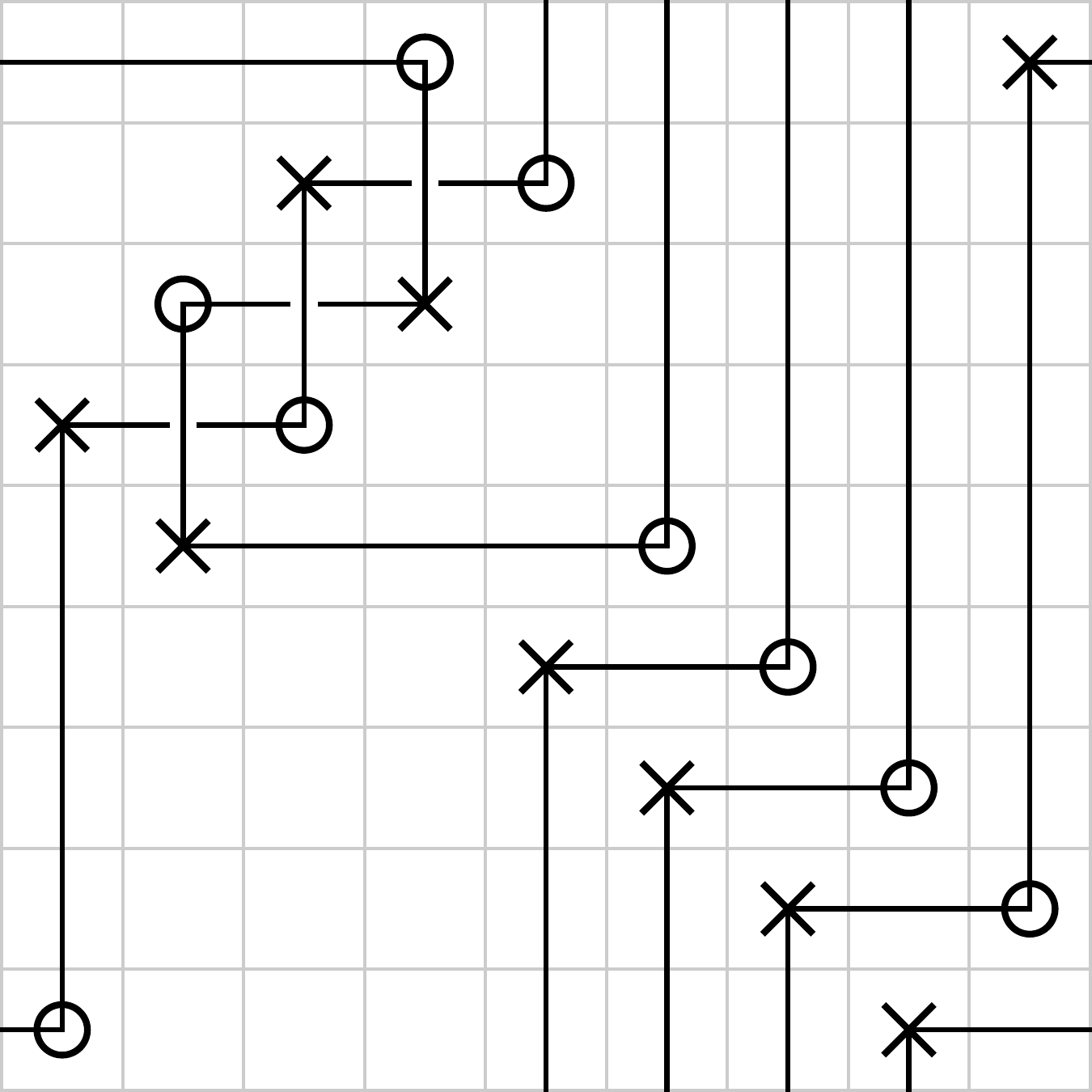}
    \caption{Left: a planar grid diagram for $7_3$ with $7$ positive crossings. Right: the same diagram drawn on the torus, with one of the twist regions absorbed, removing $4$ positive crossings.}
    \label{fig:absorb_grid}
\end{figure}

An $\eps$-clasped twist-knot diagram has
$\tcn_\eps\leq2$ by absorbing its twist region. We will show shortly (Corollary~\ref{cor:hyperbolic}) that whenever that twist knot is hyperbolic (which is always, except for the trefoil and unknot), its $\tcn_\varepsilon$ is exactly two, giving an infinite (non-torus) family with one signed value determined.

\section{One crossing}\label{sec:one}

Choose oriented longitude--meridian coordinates $(\lambda,\mu)$ on $T$,
where $\lambda$ is a longitude and $\mu$ a meridian of the inner solid
torus $V_0$, and $\lambda$ bounds a disc in the outer solid torus $V_1$. Write
$(p,q)=p\lambda+q\mu$, and orient these curves so that an inner $(p,q)$-curve and an outer $(r,s)$-curve have linking
number $ps$, and the torus framing of a primitive $(a,b)$-curve is $ab$.
A primitive slope $(a,b)$ represents the unknot precisely when
$\min\{|a|,|b|\}\leq1$.

\begin{figure}
\centering
\includegraphics[width=0.3\linewidth]{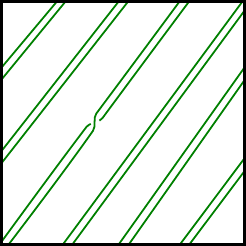}
\caption{Example of a $1$-crossing toroidal diagram, with the $(3,4)$-torus knot as companion.}
\label{fig:1_crossing}
\end{figure}

It is then fairly straightforward to classify all knots for which $\tcn_\eps = 1$, one example being shown in Figure~\ref{fig:1_crossing}.  Write $\cable_{r,s}(K)$ for the cable represented by $r\lambda_K+s\mu_K$ on
$\partial N(K)$, with $r>0$, $\lambda_K$ the Seifert longitude and $\mu_K$ the
meridian. 

\begin{lem}\label{lem:oneprojection}
A one-crossing toroidal knot diagram represents either a possibly trivial
torus knot, or
\begin{equation*}
\cable_{2,\,2pq+\eps}\bigl(T(p,q)\bigr),
\end{equation*}
where $\eps$ is the crossing sign and $(p,q)$ is primitive.
\end{lem}
\begin{proof}
Consider the single vertex $4$-valent graph given by discarding the over/under information at the crossing. If a loop bounds an empty
disc on $T$, the crossing can be removed by a Reidemeister-I move. If a contractible loop
contains the other loop, the entire graph is in a disc and again represents the
unknot. Thus a nontrivial reduced case must be made by two disjoint (except
at the crossing) essential loops; separating their common vertex makes them parallel essential
circles.

There is just one reduced one-crossing projection on the torus up to a
homeomorphism~\cite[Section 2]{AM}. 
The annular projection is the closure of the two-strand braid $\sigma_1^\eps$: traversing the knot through the unique crossing gives two strands running parallel around the core of the annulus and joined by a single crossing. Its oriented smoothing consists of
two coherently oriented parallel curves. If they have slope $(p,q)$,
this is a two-cable with one braid crossing relative to the surface framing.
Converting that framing to our preferred longitude yields the result.
\end{proof}

\begin{cor}\label{cor:oneclassification}
For a fixed sign $\eps$, 
\[
\tcn_\eps(K)=1 \Longleftrightarrow K=\cable_{2,\,2pq+\eps}\bigl(T(p,q)\bigr)
\]
for some primitive pair $(p,q)$ with $|p|,|q|>1$.
\end{cor}
\begin{proof}
If $\tcn_\eps(K)=1$, Lemma~\ref{lem:oneprojection} gives the cable unless $K$ is a torus knot (which is excluded by Proposition~\ref{prop:basic}). If the cable companion is unknotted, its
two-cable is also a torus knot, so $|p|,|q|>1$ is necessary.
Conversely, the closure of $\sigma_1^\eps$ in an annulus of slope $(p,q)$
on $T$ gives a one-crossing diagram of the displayed cable. If the  companion
is nontrivial, this cable is a satellite knot, hence is neither a
torus knot nor the unknot, and we can conclude.
\end{proof}

\begin{cor}\label{cor:not_both_1}
No knot satisfies \[\tcn_+(K) = \tcn_-(K) = 1.\]
In particular, no amphichiral knot can have $\tcn_\pm =1$.
\end{cor}
\begin{proof}
Suppose otherwise. Corollary~\ref{cor:oneclassification} gives
\[
K=\cable_{2,\,2pq+1}\bigl(T(p,q)\bigr)=\cable_{2,\,2p'q'-1}\bigl(T(p',q')\bigr),
\]
with both companions nontrivial. The uniqueness of a knot's cable
realisation~\cite[Lemma~2.7]{BGH} identifies the companions and the
cabling coefficients. Isotopic nontrivial torus knots have the same
product of slope parameters, so $pq=p'q'$. Equality of the cabling
coefficients would therefore give a contradiction.
The amphichiral statement follows from Proposition~\ref{prop:basic}.
\end{proof}

\begin{cor}\label{cor:hyperbolic}
If $K$ is hyperbolic, then
\[
 \tcn_\pm(K)\geq2.
\]
\end{cor}
\begin{proof}
No case in the proof of Lemma~\ref{lem:oneprojection} is hyperbolic.
\end{proof}

\begin{example}\label{ex:figure-eight}
We can now prove that \[
 \tcn_\pm(4_1)=2.
\]
\begin{figure}
\centering
\includegraphics[width=0.2\linewidth]{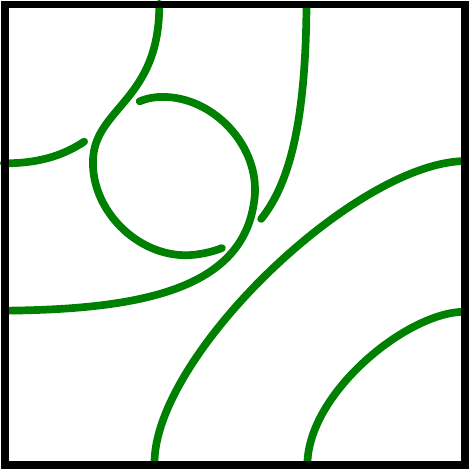} \hspace{0.5cm}
\includegraphics[scale=0.32]{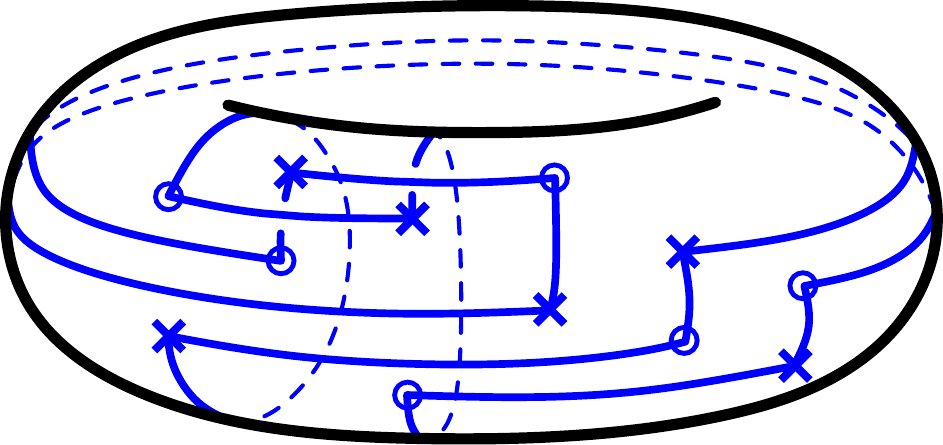}
\caption{Two ways of visualising a toroidal diagrams, showing $\tcn_\pm (4_1) = 2$. }
\label{fig:4_1}
\end{figure}

Indeed the diagram in Figure~\ref{fig:4_1} shows that $\tcn_+ (4_1) \le 2$. Using the previous corollary, together with the amphichirality of $4_1$, we get the exact value for both signs. Note that the same result also follows from Proposition~\ref{prop:absorb}.
\end{example}

\section{Two crossings}\label{sec:two}

It would be tempting to try to characterise all knots with $\tcn_\varepsilon = 2$ as being (suitably framed) Whitehead doubles or $2$-cables of a torus knot. The following remark shows the situation is more complex.

\begin{rem}\label{rem:not_all_2}
Let
\[
 K=T(5,3;2,1)=\widehat{(\sigma_1\sigma_2\sigma_3\sigma_4)^3\sigma_1^2}.
\]
As noted in~\cite[Section~4]{MT}, this knot is $P(-2,3,7)$, which is hyperbolic and has genus five.
The ``$T(5,3)$ part'' carries no crossings on the torus, leaving only the
positive full twist. This construction and
Corollary~\ref{cor:hyperbolic} give
\begin{equation}\label{eq:pretzel}
 \tcn_+\bigl(P(-2,3,7)\bigr)=2.
\end{equation}

Given its genus, this knot is not a Whitehead double, and it is not a nontrivial cable, since it is hyperbolic. In particular, the description of knots with $\tcn_\eps=2$ as clasped doubles or cables
can not be exhaustive. 
\end{rem}

Suppose an oriented knot diagram on $T$ has exactly two double points $A,B$.
Forget the over/under information. The cyclic orders at the crossings, together
with the pairings of opposite edges, determine a ribbon graph embedded on the torus. 

\begin{figure}
\centering
\includegraphics[scale=0.35]{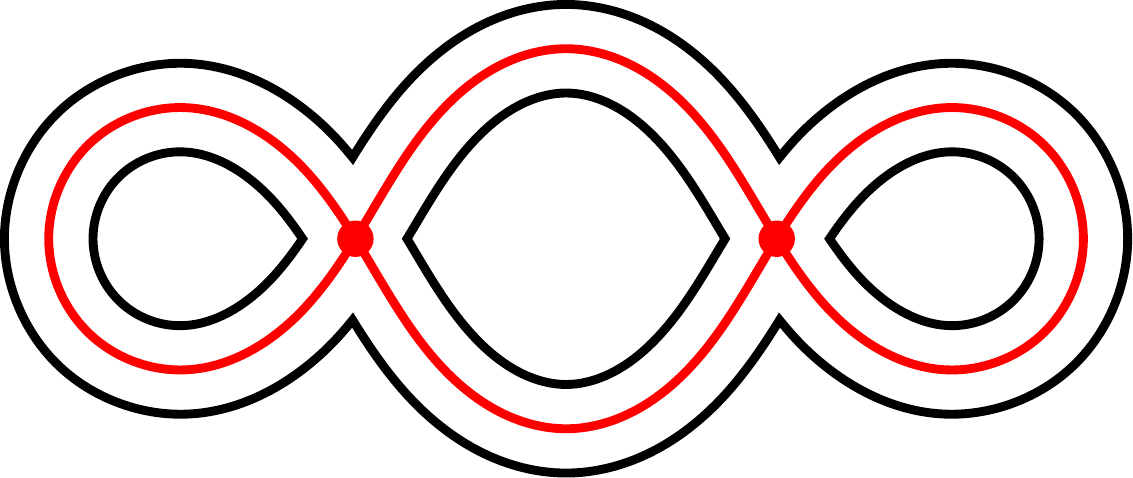}\hspace{1cm}\includegraphics[scale=0.35]{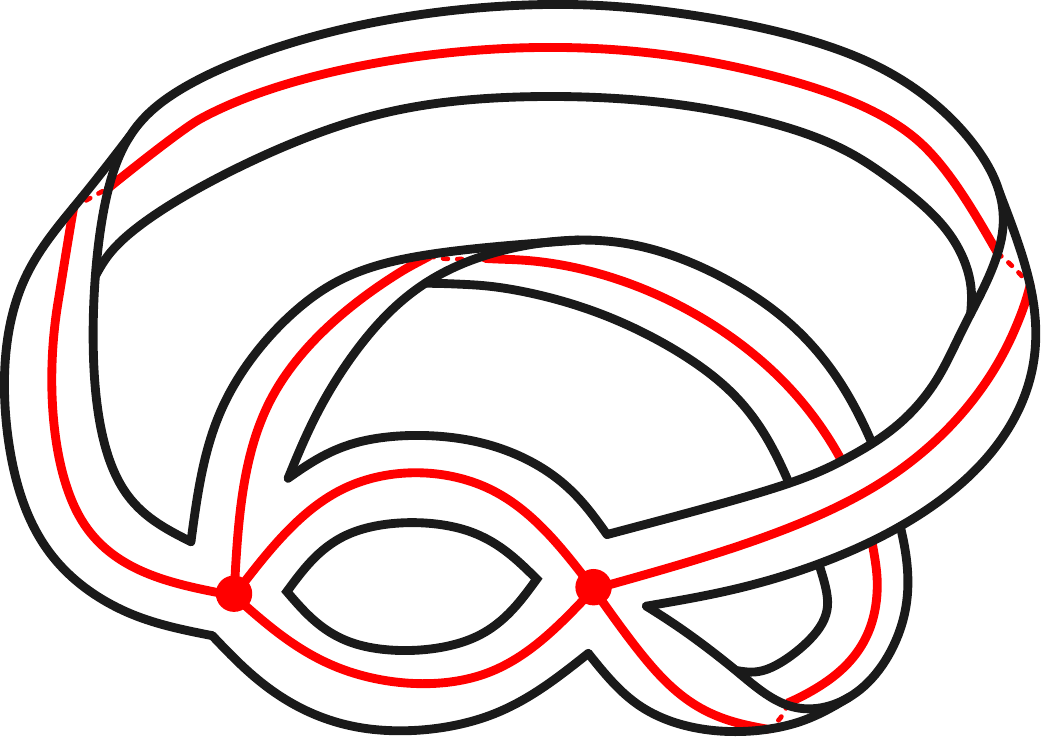}
\caption{The two possible two-crossing Gauss word types. On the left the ribbon graph for $AABB$. On the right, the same for $ABAB$. }
\label{fig:ribbon}
\end{figure}

\begin{prop}\label{prop:ribbon}
Let $D$ be a toroidal knot diagram with two crossings. Up to cyclic
permutation, reversal and relabelling, its (unsigned) Gauss word is
$AABB$ or $ABAB$.
\begin{itemize}
\item In the $AABB$ case, the graph has one loop at each vertex and two
joining edges. Its regular neighbourhood is a four-holed sphere.
\item In the $ABAB$ case, the graph has four edges joining the vertices.
Its regular neighbourhood is a two-holed torus.
\end{itemize}
Furthermore, in the $ABAB$ case the complementary regions are a bigon and a hexagon.
\end{prop}
\begin{proof}
If $m$ is the number of edges joining the two vertices and $\ell_A,\ell_B$ are
the numbers of loops, then
\[
 2\ell_A+m=4=2\ell_B+m.
\]
Connectedness gives $m>0$, hence either $(m,\ell_A,\ell_B)=(2,1,1)$ or $(4,0,0)$.
Reading the crossing labels along the knot gives the two possible Gauss words.
In either case the graph, and hence its regular neighbourhood, has Euler
characteristic $-2$; see Figure~\ref{fig:ribbon}.

In the $AABB$ case, complete oriented smoothing yields three circles.
Recovering the crossings joins their annular neighbourhoods by two bands.
Since the resulting neighbourhood is connected, the two bands join
different components successively. Its genus is therefore zero, and its
Euler characteristic shows that it has four boundary components.

In the $ABAB$ case, smooth a single crossing. The resulting two embedded
curves meet transversely once, so their union has a once-punctured-torus
neighbourhood. 
Recovering the smoothed crossing adds one band to this neighbourhood. It still has genus one, since it
is contained in $T$, and now has two boundary components. In the
complementary disc, whose boundary sides alternate between the two
curves, the band joins sides belonging to different curves. These
sides are adjacent, so the band cuts off a bigon; the other region
is a hexagon. 
\end{proof}

We can now use these two Gauss-word cases to obtain several 
constraints, which will lead to obstructions to two-crossing diagrams.

\begin{lem}\label{lem:cobordism}
Let $D$ be a toroidal diagram of a knot $K$ with $c$ crossings, and let
$L_0\subset T$ be its complete oriented smoothing, with $s$ components.
There is a connected oriented cobordism $F\subset S^3\times[0,1]$
from $K$ to $L_0$, satisfying
\begin{equation}\label{eq:cobgenus}
 2g(F)=c-s+1.
\end{equation}
The essential components of $L_0$, if any, are parallel on $T$, but their
orientations might disagree. The remaining components bound discs in $T$.
\end{lem}
Note that essential and contractible components may occur together, so $L_0$ need not be a torus link in the usual sense.
\begin{proof}
Start with the product cobordism on $K$ and attach one oriented saddle at each
crossing. The resulting surface is connected, has Euler characteristic $-c$,
and has $s+1$ boundary components. Substituting in
$\chi(F)=2-2g(F)-(s+1)$ gives~\eqref{eq:cobgenus}.
\end{proof}

\begin{rem}\label{rem:s_and_tau}
For $c=2$, the $ABAB$ and $AABB$ cases from Proposition~\ref{prop:ribbon} have $(s,g(F))=(1,1)$ and $(3,0)$,
respectively. In the first case $L_0$ is an unknot or torus knot $J$, and the
genus-one cobordism from Lemma~\ref{lem:cobordism} gives
\begin{align}
 |s(K)-s(J)|&\leq2,\label{eq:ras}\\
 |\tau(K)-\tau(J)|&\leq1.\label{eq:tau}
\end{align}
Here $s$ denotes Rasmussen's invariant~\cite{Rasmussen}, and $\tau$
denotes the Ozsv\'ath--Szab\'o invariant~\cite{OS}. 
\end{rem}

\begin{defn}
A toroidal diagram is \emph{annular} if its projection is contained in an
embedded essential annulus in $T$. It is \emph{cellular} if every component of
the complement of its projection in $T$ is a disc. 
\end{defn}
These alternatives are exhaustive for toroidal knot diagrams.
Indeed, if a connected regular neighbourhood of the projection has genus
one, its complementary components are discs. If it has genus zero, the
complement contains an essential curve disjoint from the projection;
cutting $T$ along that curve gives a supporting annulus  (this includes projections supported on a disc as a special case).\\ For a two-crossing knot
diagram, Proposition~\ref{prop:ribbon} identifies the $AABB$ case as
annular and the $ABAB$ case as cellular.

\begin{prop}\label{prop:poly-geometric}
Let $K$ be hyperbolic and suppose it admits a toroidal diagram with exactly
two crossings, both of sign $\eps$. At least one of the following holds.
\begin{enumerate}
\item The diagram is annular. Then $g(K)\leq1$, and changing one
$\eps$-crossing unknots $K$.
\item The diagram is cellular. Changing one $\eps$-crossing, followed by a
Reidemeister-II move, produces a (possibly trivial) torus knot $J$. Oriented smoothing
one of the crossings produces a two-component link $L$ whose projection
consists of two embedded essential curves intersecting once.
\end{enumerate}
\end{prop}
\begin{proof}
A diagram supported on a disc and having at most two crossings represents the unknot.
A nonprime projection has a local summand with at most two crossings; this
summand is unknotted and can be removed, leaving at most one crossing.
Lemma~\ref{lem:oneprojection} excludes both possibilities for a hyperbolic $K$.
We may therefore use the three prime two-crossing projections
of~\cite[Fig.~4]{AM}, shown in Figure~\ref{fig:two_crossings_AM}. This classifies projection types up to homeomorphisms of the torus.

\begin{figure}
\centering
\includegraphics[width=0.5\linewidth]{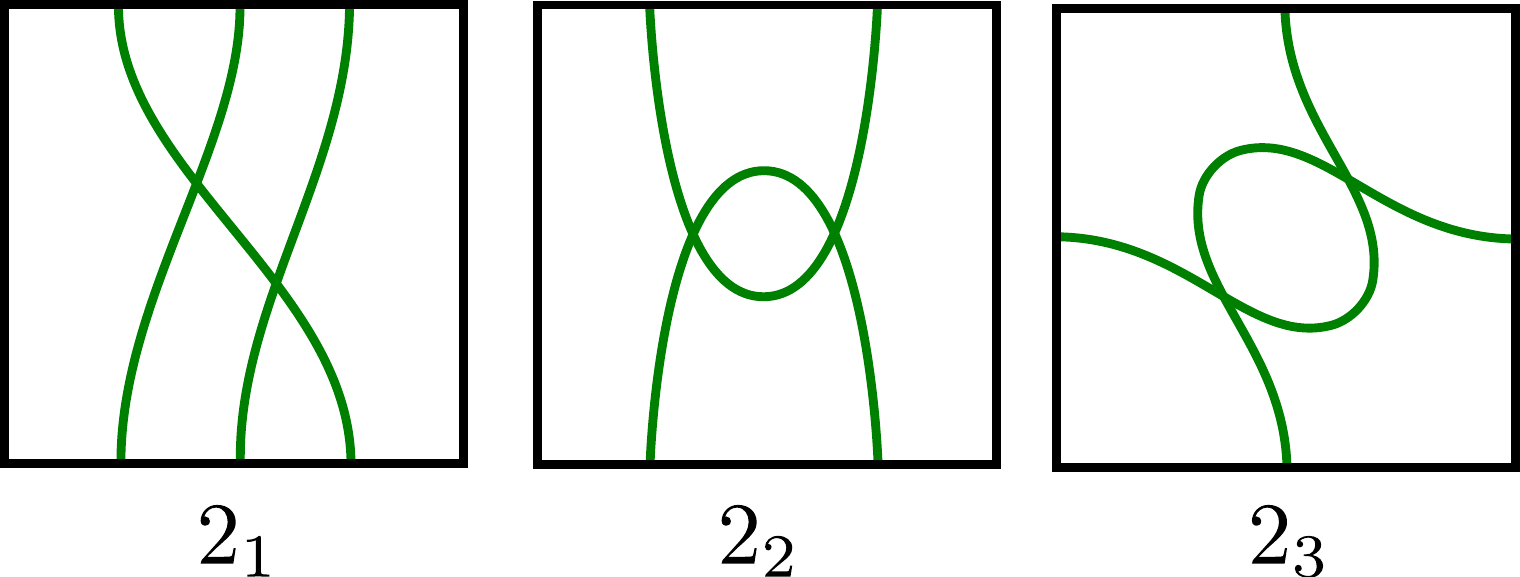}
\caption{The only possible prime toroidal projections with two double points, up to homeomorphism of the torus.}
\label{fig:two_crossings_AM}
\end{figure}
 
The first annular case (denoted by $2_1$ in Figure~\ref{fig:two_crossings_AM}) has three coherently oriented essential parallels
as its complete smoothing. Restoring the crossings gives the closure of
$\sigma_1^\eps\sigma_2^\eps$ around their common core, hence a three-cable of a
torus knot. This is a satellite or a torus knot and is again excluded by hyperbolicity.
The other annular template ($2_2$ in Figure~\ref{fig:two_crossings_AM}) has two oppositely oriented essential smoothing
curves and one contractible curve. Join the essential curves by their annulus
and cap the contractible curve by a disjoint disc. Restoring the two crossings
attaches two oriented bands, giving a Seifert surface of genus one. Changing a clasp crossing gives a Reidemeister-II
cancellation. The remaining embedded curve has zero homology class on $T$,
hence it is the unknot.

The cellular case ($2_3$ in Figure~\ref{fig:two_crossings_AM}) has a complementary bigon and hexagon by Proposition~\ref{prop:ribbon}.
Changing one crossing makes its bigon removable by a Reidemeister-II move,
leaving an embedded circle on $T$. Smoothing one crossing instead gives two
embedded curves whose only intersection is the remaining crossing. Their
algebraic intersection number is $+1$ or $-1$, so neither is
null-homologous. Moreover, any integer dividing either homology class
would divide their intersection number. Thus both curves are essential
and primitive.
\end{proof}

Write $D_\eps(J,w)$ for the $w$-twisted Whitehead double of $J$, with clasp crossings of sign $\eps$ and twisting measured relative to
the preferred longitude (see \textit{e.g.}~\cite{HeddenWhitehead}).

\begin{lem}\label{lem:annularpattern}
Suppose a two-crossing diagram of $K$ is the annular clasp case
described in the proof of Proposition~\ref{prop:poly-geometric}, with both
crossings of sign $\eps$. Let $(p,q)$ be the primitive slope of its
supporting annulus. Then
\[
 K=D_\eps\bigl(T(p,q),pq\bigr).
\]
If $K$ is hyperbolic, its companion $T(p,q)$ is unknotted, so $K$ is an
ordinary twist knot.
\end{lem}
\begin{proof}
The two essential loop edges of the annular clasp projection are parallel,
and its two joining edges bound the disc bigon. Cut the supporting annulus
along a spanning arc meeting each loop edge once and avoiding the bigon.
The resulting rectangle contains the standard two-crossing clasp tangle.
Regluing the two copies of the spanning arc identifies this diagram with
the Whitehead pattern in the thickened annulus. The two long strands follow
oppositely oriented parallels of its core, so their framing is precisely
the annular framing. The core is $T(p,q)$, and its annular framing is $pq$
relative to its preferred longitude. This gives
$K=D_\eps(T(p,q),pq)$.

If $T(p,q)$ were nontrivial, its Whitehead double would be a satellite
knot. Thus hyperbolicity forces the companion to be unknotted.
\end{proof}

\begin{rem}
For a hyperbolic knot, the annular case forces both genus and unknotting
number to be $1$. This allows us to exclude this case for knots such as $7_4$ and $8_3$, which have genus one but
unknotting number two. 
\end{rem}

\subsection{Concordance restrictions}

Let $\eta$ denote either $\tau$ or Rasmussen's $s/2$. Both satisfy the crossing-change inequality below; see~\cite[Corollary~1.5]{OS} for $\tau$ and~\cite{Rasmussen}, together with the argument of~\cite[Corollary~3]{Livingston}, for $s/2$:
\begin{equation}\label{eq:poly-crossingnu}
 \eta(K_+)-1\leq\eta(K_-)\leq\eta(K_+).
\end{equation}

The unknot has $\eta=0$, and a nontrivial torus knot has
\begin{equation}\label{eq:poly-torusnu}
 \eta(T(P,Q))=\sgn(PQ)\frac{(|P|-1)(|Q|-1)}2.
\end{equation}

\begin{cor}\label{cor:poly-targetnu}
In the cellular case of Proposition~\ref{prop:poly-geometric},
\begin{equation}\label{eq:poly-targets}
 \eta(J)\in\{\eta(K),\eta(K)-\eps\}.
\end{equation}
In the annular case,
\begin{equation}\label{eq:poly-annularnu}
 \eta(K)\in\{0,\eps\}.
\end{equation}
Thus the possible nontrivial `target' torus knots form a finite list determined
by $\eta(K)$ and $\eps$.
\end{cor}
\begin{proof}
Apply~\eqref{eq:poly-crossingnu} to the crossing change in
Proposition~\ref{prop:poly-geometric}, with $J=\bigcirc$ in the annular case.
For a nontrivial torus knot, fixing $\eta(J)$ fixes the sign of $PQ$ and
the positive product $(|P|-1)(|Q|-1)$, so only finitely many knot types occur.
\end{proof}

As a consequence, a hyperbolic knot with $g(K)>1$, $u(K)>1$, or
$\eta(K)\notin\{0,\eps\}$ can not have an annular two-crossing diagram of
sign $\eps$. 

Now, choose $K$ or its mirror so that $\eta(K)\geq0$. The first target lists are
\begin{equation*}\label{eq:poly-smalltargets}
\begin{array}{c|c|c}
\eta(K)&\eps=+1&\eps=-1\\ \hline
0&\bigcirc,\ \overline{T(2,3)}&\bigcirc,\ T(2,3)\\
1&\bigcirc,\ T(2,3)&T(2,3),\ T(2,5)\\
2&T(2,3),\ T(2,5)&T(2,5),\ T(2,7),\ T(3,4).
\end{array}
\end{equation*}

\subsection{Slopes and the Conway obstruction}

Write
\[
 \nabla_K(z)=1+a_2(K)z^2+a_4(K)z^4+\cdots
\]
for the Conway polynomial of $K$.

\begin{lem}\label{lem:annularclasp}
If $K$ has an annular clasp diagram with core slope $(p,q)$ and crossing sign $\eps$, then
\[
 a_2(K)=-\eps pq.
\]
In particular, if $|a_2(K)|<6$, then
\[
 K=D_\eps\bigl(\bigcirc,-\eps a_2(K)\bigr)
\]
is a twist knot.
\end{lem}
\begin{proof}
Smoothing one clasp crossing and removing the remaining curl gives two
oppositely oriented surface parallels of $T(p,q)$, with linking number $-pq$.
Changing the clasp crossing gives the unknot. The Conway skein relation and
the linking number coefficient~\cite[Section 2.2]{CM} therefore give
$a_2(K)=-\eps pq$.
If $|pq|<6$ and $\gcd(p,q)=1$, at least one of $|p|,|q|$ is at most one.
Thus the annular core is an unknot; Lemma~\ref{lem:annularpattern}
then yields the conclusion.
\end{proof}

\begin{prop}\label{prop:poly-slopes}
Let $D$ be a cellular toroidal diagram of a knot $K$ with two crossings
of sign $\eps$. Let $J$ be obtained by changing one crossing, and $L$
by taking its oriented smoothing. Label the components of $L$
so that the component passing under at the remaining crossing has slope
$(p,q)$, and the other has slope $(r,s)$. Put $(P,Q)=(p+r,q+s)$.
Then the target $J$ is $T(P,Q)$, and
\begin{align}
 ps-qr&=\eps,\label{eq:poly-det}\\
 a_2(K)-a_2(J)&=\eps ps.\label{eq:poly-a2}
\end{align}
In particular, both $(p,q)$ and $(r,s)$, and their sum and difference, are
primitive.
\end{prop}
\begin{proof}
By Proposition~\ref{prop:ribbon}, changing the chosen crossing makes
the complementary bigon removable by a Reidemeister-II move. Thus $J$
has a crossing-free toroidal diagram.\\
Push the underpassing component of $L$ slightly into the inner solid
torus. The two curves now have linking number $ps$.
Exchanging their heights gives linking number $qr$. The unique crossing has
changed from sign $\eps$ to sign $-\eps$, so the linking-number difference is
$\eps$, proving~\eqref{eq:poly-det}.

Oriented smoothing preserves the total homology class, so the original
diagram has class $(p+r,q+s)$. The resulting
curve $J$ is embedded, giving $J = T(P,Q)$.
A common divisor of $P,Q$ divides
$pQ-qP=\eps$; the other primitivity statements follow in the same way.

For the skein triple $(K,J,L)$ we get
\begin{equation}\label{eq:poly-conwayskein}
 \nabla_K(z)-\nabla_J(z)=\eps z\nabla_L(z).
\end{equation}
The coefficient of $z$ in the Conway polynomial of a two-component link is its
linking number~\cite[Section~2.2]{CM}. Comparing the $z^2$ coefficients and using
$\operatorname{lk}(L)=ps$ gives~\eqref{eq:poly-a2}.
\end{proof}

It is straightforward (see \textit{e.g.}~\cite{AL}) to compute \begin{equation}\label{eq:poly-torusa2}
 a_2(T(P,Q))=\frac{(P^2-1)(Q^2-1)}{24}.
\end{equation}
For a fixed nontrivial target $T(P,Q)$ put
\[
 M=\eps\bigl(a_2(K)-a_2(T(P,Q))\bigr).
\]
Substituting $r=P-p$ and $q=Q-s$ gives
\[
 \eps=ps-(Q-s)(P-p)=pQ+Ps-PQ.
\]
Thus Equations~\eqref{eq:poly-det} and \eqref{eq:poly-a2} become
\begin{equation}\label{eq:poly-diophantine}
 ps=M,\qquad pQ+Ps=PQ+\eps.
\end{equation}

\begin{prop}\label{prop:poly-arithmetic}
For a nontrivial target $T(P,Q)$, $M=0$ can not occur. For $M\ne0$,
all solutions of~\eqref{eq:poly-diophantine} are obtained by enumerating
the signed factor pairs $ps=M$ satisfying $pQ+Ps=PQ+\eps$. 
\end{prop}
\begin{proof}
If $ps=0$, then~\eqref{eq:poly-det} gives $qr=-\eps$, so $|q|=|r|=1$.
If $p=0$, then $|P|=1$; if $s=0$, then $|Q|=1$. Either case implies that
$J$ is an unknot. For nonzero $M$, there are only finitely many signed
factor pairs, and the stated substitutions reconstruct every solution.
\end{proof}

\begin{rem}\label{rem:poly-discriminant}
Equivalently, set $u=pQ$, $v=Ps$ and $S=PQ+\eps$. Then
$u+v=S$ and $uv=PQM$, so $u,v$ are the roots of
\[
 x^2-Sx+PQM=0.
\]
Its discriminant is
\begin{equation}\label{eq:poly-discriminant}
 \mathcal D=S^2-4PQM.
\end{equation}
By construction, it must be a nonnegative square, and the roots
\[
 u=\frac{S+\sqrt{\mathcal D}}2,\qquad
 v=\frac{S-\sqrt{\mathcal D}}2
\]
must be integers satisfying $Q|u$ and $P|v$ or $Q|v$ and $P|u$. Set
$p=u/Q$, $s=v/P$, $q=Q-s$ and $r=P-p$.
Conversely, these integrality and divisibility conditions reconstruct
every (integral) solution to~\eqref{eq:poly-diophantine}.
\end{rem}

Note that simultaneously reversing both smoothing components sends
$(p,q,r,s)$ to $(-p,-q,-r,-s)$.
Exchanging the two Heegaard solid tori sends it to $(s,r,q,p)$.
Both operations preserve $ps$ and $ps-qr$, while sending
$(P,Q)$ to $(-P,-Q)$ and $(Q,P)$, respectively.

\begin{example}\label{ex:poly-five-two}
Choose the mirror representative with $\eta(5_2)=1$. Its Conway polynomial is $\nabla_{5_2}(z) = 1+2z^2$.
Suppose it has an all-negative two-crossing diagram. The annular case is
excluded by~\eqref{eq:poly-annularnu}; in the cellular case the only possible
targets are $T(2,3)$ and $T(2,5)$. For the first, $M=-1$ and the equations are
$ps=-1$, $3p+2s=5$. The two factor pairs give $3p+2s=1,-1$, not $5$.
For the second, $M=1$ and the equations are $ps=1$, $5p+2s=9$; the two values
are $7,-7$, not $9$. Thus $\tcn_-(5_2)\geq3$.
The positive clasp construction of Proposition~\ref{prop:absorb}, together with Corollary~\ref{cor:hyperbolic}, gives $\tcn_+(5_2)=2$ for this representative.
\end{example}

\begin{lem}\label{lem:poly-hopf}
If a cellular two-crossing diagram has target $J=\bigcirc$ and $|a_2(K)|=1$, then
\[
 \nabla_K(z)=1+a_2(K)z^2.
\]
\end{lem}
\begin{proof}
Here $ps=\eps a_2(K)=\pm1$, hence $|p|=|s|=1$. One component of the smoothing is isotopic
to the core of the inner solid torus, and the other to the core of
the outer solid torus. Thus $L$
is an oriented Hopf link and $\nabla_L(z)=ps\,z$. The result follows by the polynomial's skein relation (in the special case shown in Equation~\eqref{eq:poly-conwayskein}).
\end{proof}

\begin{example}\label{ex:poly-conway}
For $6_3$, $\eta=0$ and $\nabla=1+z^2+z^4$; the annular case is excluded by
genus. For either crossing sign the possible targets are the unknot and a trefoil. The trefoil has the same $a_2=1$, so $M=0$ excludes it, while Lemma~\ref{lem:poly-hopf} excludes the unknot. Thus $\tcn_\pm(6_3)\geq3$.

For $7_6$ choose the mirror representative with $\eta=1$, and use $\nabla=1+z^2-z^4$.
The same tests exclude every target except, for $\eps=-1$, the solution
$(p,q,r,s)=(1,3,1,2)$ with $J=T(2,5)$. Its smoothing link is the positive
$T(2,4)$ link: push the inner $(1,3)$-curve to the inner core, leaving the outer
$(1,2)$-curve. Since $\nabla_{T(2,4)}=2z+z^3$, the skein relation would give
\[
 \nabla_K=(1+3z^2+z^4)-z(2z+z^3)=1+z^2,
\]
a contradiction. Consequently, $\tcn_\pm(7_6)\geq3$.
\end{example}

\subsection{Obstructions from the Jones polynomial}\label{sec:poly-jones}

Consider now the Jones polynomial $V_K(t)$, normalised by $V_{\bigcirc}(t)=1$, with its skein relation~\cite{Jones,Kauffman}
\begin{equation}\label{eq:poly-jonesskein}
 t^{-1}V_{L_+}(t)-tV_{L_-}(t)
 =\left(t^{1/2}-t^{-1/2}\right)V_{L_0}(t).
\end{equation}
For coprime positive $a,b$, we get~\cite{BD}
\begin{equation}\label{eq:poly-torusjones}
 V_{T(a,b)}(t)=t^{\frac{(a-1)(b-1)}2}
 \frac{1-t^{a+1}-t^{b+1}+t^{a+b}}{1-t^2}.
\end{equation}
We will also use the following formula for ordinary twist knots.

\begin{lem}\label{lem:annularjones}
For every $w\in\Z$,
\begin{align*}
 V_{D_+(\bigcirc,w)}(t)
 &=\frac{t^3+t+t^{-2w}-t^{3-2w}}{1+t},\\
 V_{D_-(\bigcirc,w)}(t)
 &=V_{D_+(\bigcirc,-w)}(t^{-1}).
\end{align*}
\end{lem}
\begin{proof}
Let $L_w$ be the oppositely oriented boundary of a $w$-framed annulus with
unknotted core. Reversing one component of the coherently oriented link
$T(2,2w)$ leaves the bracket unchanged and decreases the total writhe by $4w$.
Consequently,
\[
 V_{L_w}(t)=t^{-3w}V_{T(2,2w)}(t).
\]
For $V_m=V_{T(2,m)}$, the skein relation gives
$V_m=t^2V_{m-2}+(t^{3/2}-t^{1/2})V_{m-1}$.
Starting from $V_0=-t^{1/2}-t^{-1/2}$ and $V_1=1$, iterating this recurrence forwards and backwards gives
\[
 V_{T(2,2w)}(t)
 =-t^{w-1/2}\frac{t^{2w+1}+t^2+t+1}{1+t}.
\]
Changing one positive clasp crossing unknots the double, while smoothing it
gives $L_w$. Hence
\[
 t^{-1}V_{D_+(\bigcirc,w)}-t
 =(t^{1/2}-t^{-1/2})V_{L_w}.
\]
Substitution proves the first formula. Mirroring reverses both the clasp sign
and the framing, proving the second.
\end{proof}

\begin{thm}\label{thm:poly-jones}
Let $D$ be a cellular toroidal diagram of a knot $K$ with two crossings of sign $\eps$. Consider the smoothing slopes of Proposition~\ref{prop:poly-slopes}. Then
\begin{equation}\label{eq:poly-jonesformula}
\displaystyle
 V_K(t)=t^\eps V_{T(p+r,q+s)}(t)
 +(1-t^\eps)t^{3ps}V_{T(p-r,q-s)}(t),
 \qquad ps-qr=\eps.
\end{equation}
Both slopes $(p+r,q+s)$ and $(p-r,q-s)$ are primitive.
\end{thm}
\begin{proof}
Let $J=T(p+r,q+s)$ and $H=T(p-r,q-s)$. The link $L$ obtained by smoothing one
crossing has a one-crossing torus projection. Its two bracket resolutions are
embedded circles of slopes $(p+r,q+s)$ and $(p-r,q-s)$; oriented smoothing gives
the sum, and reversing the orientation of one component gives the difference.

Write
\[
 F(a,b)=\left(-A^3\right)^{ab}V_{T(a,b)}\left(A^{-4}\right)
\]
for the bracket of the torus-framed primitive curve (normalised so that the value on a zero-framed unknot is one). At the remaining crossing of
$L$, the bracket relation is
\begin{equation}\label{eq:poly-bracket}
 \langle L\rangle=A^\eps F(p+r,q+s)+A^{-\eps}F(p-r,q-s).
\end{equation}
The exponent
in the bracket-to-Jones normalisation is the sum of the component framing
numbers and twice their linking number. In a planar diagram realising
the surface framings, the self-crossings contribute $pq+rs$, and the
mixed crossings contribute $2\operatorname{lk}(L)=2ps$. Thus the exponent is
\[
 f=pq+rs+2ps.
\]
Using $ps-qr=\eps$, the surface framings of the resolutions satisfy
\[
 (p+r)(q+s)=f-\eps,\qquad
 (p-r)(q-s)=f-4ps+\eps.
\]
Divide~\eqref{eq:poly-bracket} by $(-A^3)^f$ and set $t=A^{-4}$. This gives
\begin{equation}\label{eq:poly-linkjones}
 V_L(t)=-t^{\eps/2}V_J(t)-t^{3ps-\eps/2}V_H(t).
\end{equation}
At the original crossing of $D$, equation~\eqref{eq:poly-jonesskein} reads
\[
 t^{-\eps}V_K-t^\eps V_J
 =\eps(t^{1/2}-t^{-1/2})V_L.
\]
Substituting~\eqref{eq:poly-linkjones} and simplifying proves the formula.
Primitivity follows from $ps-qr=\pm1$, as in
Proposition~\ref{prop:poly-slopes}.
\end{proof}

\begin{example}\label{ex:poly-joneschecks}
For $(p,q,r,s)=(1,2,-1,-1)$ and $\eps=1$, the target is $\bigcirc$, the difference
slope gives $T(2,3)$, and Equation~\eqref{eq:poly-jonesformula} gives
\[
 t+(1-t)t^{-3}(t+t^3-t^4)
 =t^{-2}-t^{-1}+1-t+t^2=V_{4_1}(t).
\]
For $(p,q,r,s)=(2,1,3,2)$ and $\eps=1$, it gives
\[
 tV_{T(5,3)}+(1-t)t^{12}
 =t^5+t^7-t^{11}+t^{12}-t^{13},
\]
the polynomial of the $P(-2,3,7)$ example from Remark~\ref{rem:not_all_2}. Finally the last possible tuple
$(1,3,1,2)$ with $\eps=-1$ predicts $t+t^3-t^4$, again excluding
$7_6$, as in Example~\ref{ex:poly-conway}.

\end{example}

To turn Theorem~\ref{thm:poly-jones} into an effective obstruction, we
must enumerate its possible torus knot targets given $\eta(K)$, $a_2(K)$
and $\eps$.
For nontrivial targets, Corollary~\ref{cor:poly-targetnu} and
Proposition~\ref{prop:poly-arithmetic} give finitely many slope tuples and hence
finitely many target polynomials. It remains to deal
with the infinitely many slopes representing the unknot. 

\begin{prop}\label{prop:poly-unknot}
Suppose $J=\bigcirc$ is allowed by~\eqref{eq:poly-targets}, and put
$M=\eps a_2(K)$. All candidate polynomials are obtained as follows.
\begin{enumerate}
\item If $M\notin\{0,\eps\}$, enumerate the signed factor pairs
\begin{equation}\label{eq:poly-unknotfactors}
 ps=M,\qquad qr=M-\eps,
\end{equation}
keep those such that
$\min\{|p+r|,|q+s|\}\leq1$ and evaluate~\eqref{eq:poly-jonesformula} on them.
\item If $M=0$, every admissible slope gives $V_K=1$.
\item If $M=\eps$, then 
\[
 V_K=t^\eps+(1-t^\eps)t^{3\eps}=V_{T(2,3\eps)}.
\]
\end{enumerate}
\end{prop}
As a consequence, the set of candidate polynomials is always finite (unlike the number of possible slopes).
\begin{proof}
Equations~\eqref{eq:poly-unknotfactors} are just
\eqref{eq:poly-det} and~\eqref{eq:poly-a2}, since $a_2(\bigcirc)=0$. The sum slope is
primitive and represents an unknot exactly when one coordinate has absolute
value at most one. In the first case both products are nonzero, so the signed
factorisation is enumerating every solution.

If $M=0$, either $p=0$ or $s=0$, and $qr=-\eps$ forces $|q|=|r| =1$.
Both the sum and difference slopes then represent unknots, and $ps=0$ reduces
\eqref{eq:poly-jonesformula} to $1$.\\ If $M=\eps$, then $ps=\eps$ forces $|p|=|s|=1$, while $qr=0$. Again both resolutions are unknots, giving the above
trefoil polynomial. 
\end{proof}

\begin{defn}
For $n,a\in\Z$ and $\eps\in\{\pm1\}$, let $\mathcal V_\eps(n,a)$
be the set of Laurent polynomials
\[
 t^\eps V_{T(p+r,q+s)}(t)
 +(1-t^\eps)t^{3ps}V_{T(p-r,q-s)}(t)
\]
obtained from integer quadruples $(p,q,r,s)$ satisfying
\[
 ps-qr=\eps,\qquad
 \eta\bigl(T(p+r,q+s)\bigr)\in\{n,n-\eps\},\qquad
 a_2\bigl(T(p+r,q+s)\bigr)+\eps ps=a.
\]
\end{defn}
Corollary~\ref{cor:poly-targetnu} and
Propositions~\ref{prop:poly-arithmetic} and~\ref{prop:poly-unknot}
imply that this set is finite.

\begin{cor}\label{cor:poly-effective}
Let $K$ be hyperbolic, and assume it does not admit an annular toroidal
diagram with exactly two crossings, both of sign $\eps$. If
\[
 V_K(t)\notin\mathcal V_\eps\bigl(\eta(K),a_2(K)\bigr),
\]
then $\tcn_\eps(K)\geq3$.
\end{cor}
\begin{proof}
By the hypothesis and Proposition~\ref{prop:poly-geometric}, any
two-crossing diagram of sign $\eps$ would be cellular, and its polynomial would occur in the displayed
finite set by Theorem~\ref{thm:poly-jones}.
The zero- and one-crossing cases are excluded by Corollary~\ref{cor:hyperbolic}.
\end{proof}

\section{Computations and bounds for small knots}\label{sec:census}

The specific numerical invariants and obstructions used to create
Table~\ref{tab:census} below are available in the accompanying repository~\cite{TCNcode}:
\begin{center}
\url{https://github.com/dceloriamaths/toroidal_crossing_number}
\end{center}

Table~\ref{tab:census} will provide bounds on $\tcn_\pm$ for prime knots with at most eight crossings. Before that, we characterise those with a signed value at most two:
\begin{thm}\label{thm:poly-census}
Let $K$ be a prime knot with crossing number at most eight. Up to
mirroring, the following statements hold.
\begin{enumerate}
\item For $K=3_1,5_1,7_1,8_{19}$, both signed torus crossing numbers are zero.
\item For $K=4_1$, both signed values are two.
\item Each of $5_2,6_1,7_2,8_1$ has exactly one signed value equal to two.
\item For every other prime knot in this range, both signed values are at least
three.
\end{enumerate}
Consequently, among prime knots through eight crossings,
\[
 \min\{\tcn_+(K),\tcn_-(K)\}=2
 \quad\Longleftrightarrow\quad
 K\in\{4_1,5_2,6_1,7_2,8_1\}\text{ up to mirroring}.
\]
\end{thm}
\begin{proof}
Proposition~\ref{prop:basic}, Example~\ref{ex:figure-eight} and
Proposition~\ref{prop:absorb} give the upper bounds in the first three
items, respectively. For the four twist knots in the third item,
apply Proposition~\ref{prop:absorb} to the twist region outside their
two-crossing clasp. The non-torus knots in this range are
hyperbolic~\cite{KnotInfo},
so Corollary~\ref{cor:hyperbolic} makes the upper bounds of two exact. For $5_2$ the opposite sign is excluded in
Example~\ref{ex:poly-five-two}. For $7_2$ use $\eta=1$, $a_2=3$ and $\eps=-1$.
The annular case is again forbidden by~\eqref{eq:poly-annularnu}. By Corollary~\ref{cor:poly-targetnu}, the possible cellular targets are $T(2,3)$
and $T(2,5)$: the first gives $M=-2$ and $\mathcal D=73$, which is not a square (\textit{cf.}~Remark~\ref{rem:poly-discriminant}), and the
second gives $M=0$, which is impossible for a nontrivial target by Proposition~\ref{prop:poly-arithmetic}.

For $6_1$ and $8_1$, write $a_2(K)=-n$, where respectively $n=2,3$; both have
$\eta(K)=0$. First take $\eps=+1$. In the annular case,
Lemma~\ref{lem:annularclasp} gives $K=D_+(\bigcirc,n)$, whose Jones polynomial
has extremal degrees $(-2n,2)$ by Lemma~\ref{lem:annularjones}.
In the cellular case, Corollary~\ref{cor:poly-targetnu} leaves only the nontrivial target $T(2,-3)$, with
discriminant $1-24n<0$ by Remark~\ref{rem:poly-discriminant}, so the target must be the unknot.
Proposition~\ref{prop:poly-unknot} gives the factor equations $ps=-n$ and $qr=-n-1$. Using simultaneous reversal
and exchange of the two Heegaard solid tori, normalise the unknotted sum slope
so that $p+r=1$. Then
$$ p\mid n,\qquad p-1\mid n+1,\qquad
 s=-n/p,\quad r=1-p,\quad q=(n+1)/(p-1).$$
The possible $p$ are $-2,2$ for $n=2$ and $-3,-1,3$ for $n=3$. The difference
slopes therefore give $T(2,5)$ or $T(3,4)$ in the first case, and $T(2,7)$ or
$T(3,5)$ in the second. Substituting in~\eqref{eq:poly-jonesformula}, and
including the annular candidates, gives the complete lists of possible
extremal degrees:
\[
\begin{array}{c|c|c}
 K & \eps=+1 & \eps=-1\\ \hline
 6_1 & \{(-4,2),(-3,3)\} & \{(-2,4),(-3,3)\}\\
 8_1 & \{(-6,2),(-5,2)\} & \{(-2,6),(-2,5)\}.
\end{array}
\]
The negative-sign lists follow by mirroring. The actual extremal degrees are
$(-4,2)$ or $(-2,4)$ for $6_1$, and $(-6,2)$ or $(-2,6)$ for $8_1$,
depending on the chosen mirror representative~\cite{KnotInfo}.
For each representative, exactly one sign passes these necessary tests.
Since twist-region absorption supplies a two-crossing diagram for one sign,
the other signed value is at least three.

For the other $26$ knots, their genera~\cite{KnotInfo} and
Proposition~\ref{prop:poly-geometric} exclude the annular case except for $7_4$
and $8_3$. Their Conway coefficients are respectively $4$ and $-4$, so
Lemma~\ref{lem:annularclasp} would make them ordinary twist knots with an
unknotted core. Lemma~\ref{lem:annularjones} gives Jones spans $9$ and $10$
for these annular candidates, whereas the actual spans are $7$ and $8$~\cite{KnotInfo}.
This excludes the annular case for both knots. The cases $6_3$ and
$7_6$ were also treated directly in Example~\ref{ex:poly-conway}.
Applying the finite enumeration of Corollary~\ref{cor:poly-effective}
to the invariant data in~\cite{TCNcode} shows that, except for $8_4$
and $8_{12}$, no candidate Jones span equals the actual span.
For these two exceptions, the only span-eight candidate is, up to
mirroring,
\begin{equation}\label{eq:poly-exceptionpolynomial}
 P_8(t)=t^{-6}-t^{-5}+t^{-4}-2t^{-3}+2t^{-2}-2t^{-1}+2-t+t^2.
\end{equation}
Its extremal degrees are $(-6,2)$, or $(-2,6)$ for its mirror. Those of $8_4$
are $(-5,3)$ or $(-3,5)$, and those of $8_{12}$ are $(-4,4)$. Thus neither knot
has the candidate polynomial. This excludes every cellular case and proves
the final assertion.
\end{proof}

\begin{rem}
In some cases the upper bound given by the grid-based algorithm explained after the proof of Proposition~\ref{prop:gridbound} can be more effective than the ones provided in the previous sections. For example, searching over alternative grid representatives gives
$\tcn_\pm(8_{12})\leq8$, as illustrated in Figure~\ref{fig:gridBasedTCN}.

\begin{figure}
    \centering
    \includegraphics[scale=0.2]{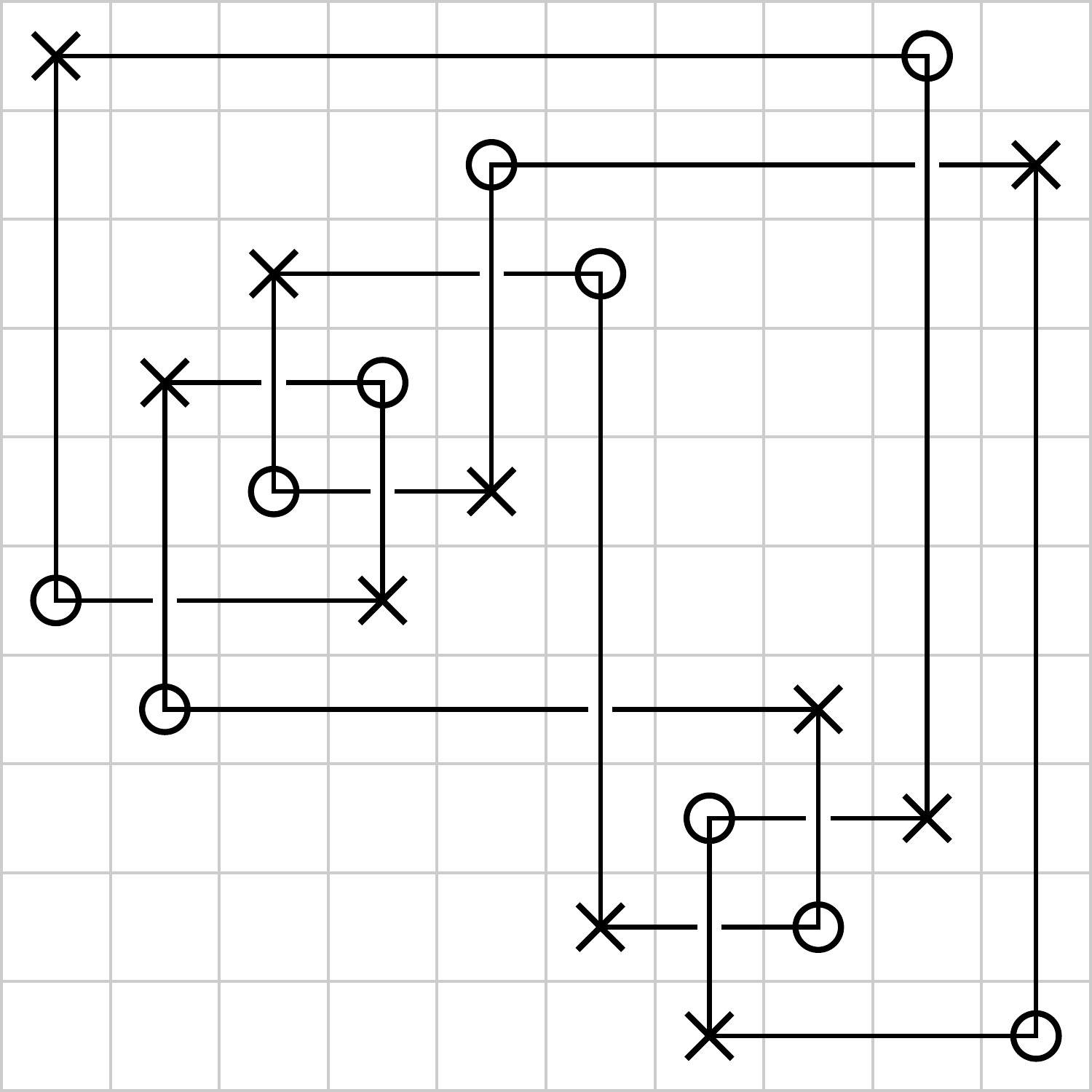}\hspace{1cm}\includegraphics[scale=0.2]{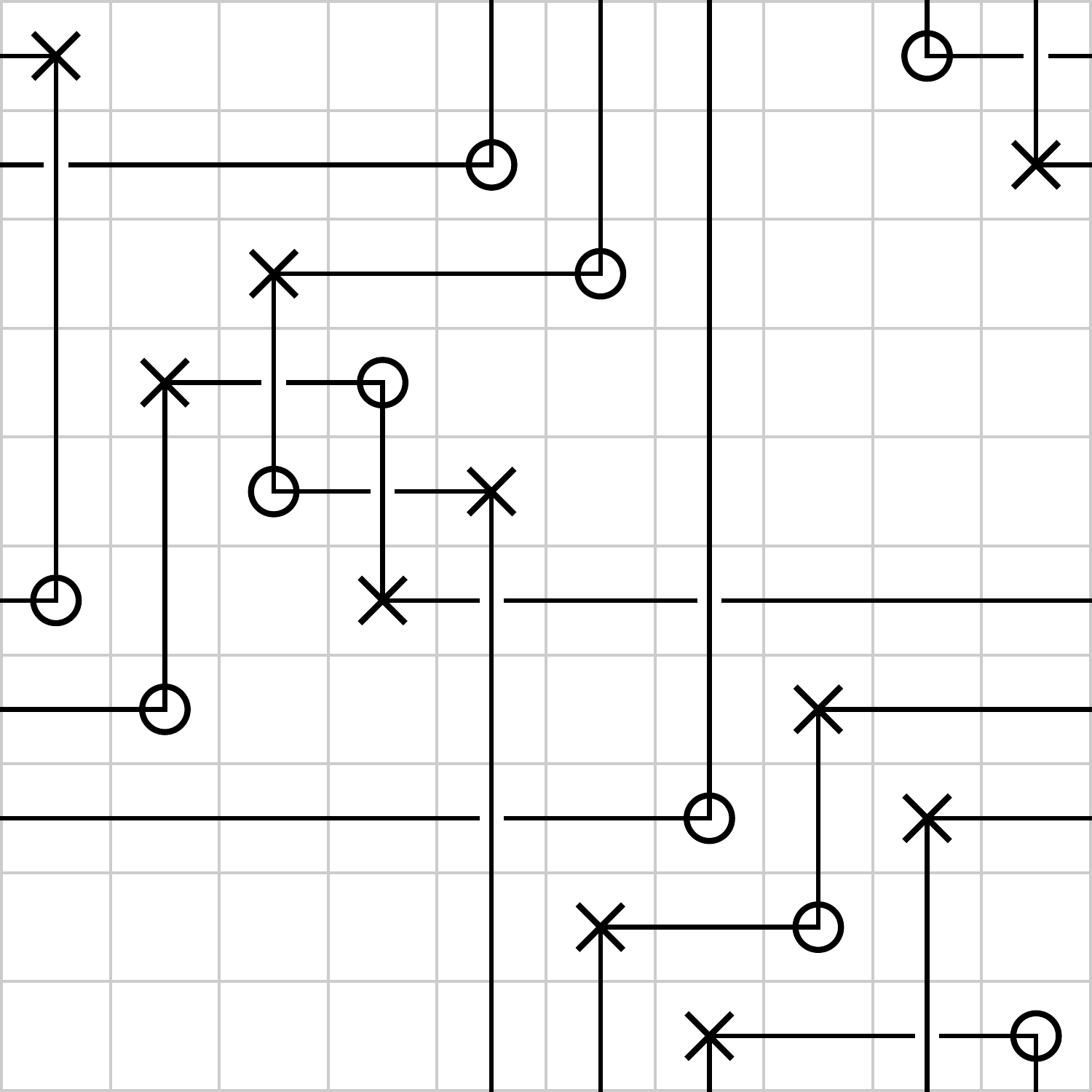}
    \caption{Left: a grid diagram for $8_{12}$. Right: a choice of horizontal and vertical routings that gives a diagram on the torus with $8$ negative crossings.}
    \label{fig:gridBasedTCN}
\end{figure}
\end{rem}

\begin{rem}\label{rem:both-two}
As a counterpoint to the last statement in Theorem~\ref{thm:poly-census}, it is interesting to note that there are infinitely many distinct knots $K$ satisfying
\[
 \tcn_+(K)=\tcn_-(K)=2.
\]
For $n\geq2$, consider the family of knots extending the example from Remark~\ref{rem:not_all_2}
\[
 K_n=\widehat{(\sigma_1\sigma_2)^{3n-1}\sigma_1^2}
     =T(3,3n-1;2,1).
\]
Writing $a=\sigma_1$, $b=\sigma_2$ and $\Delta=aba=bab$, the
braid relations give
\[
\begin{aligned}
 (ab)^{3n-1}a^2
 &=\Delta^{2n-1}ba^2
 \sim\Delta^{2n-1}ab^2\\
 &=\Delta^{2n}a^{-1}b
 \sim\Delta^{2n}aba^{-2}
 =(ab)^{3n+1}a^{-2},
\end{aligned}
\]
where $\sim$ denotes conjugacy. 
Consequently, $K_n=T(3,3n+1;2,-1)$.\\
Absorbing the torus-knot part of each presentation on $T$ leaves
only the positive or negative full twist, respectively, so
$\tcn_\pm(K_n)\leq2$.

Theorem~\ref{thm:poly-jones}, applied with
$(p,q,r,s)=(2,2n-1,1,n)$ and $\eps=1$, gives
\[
 V_{K_n}(t)
 =t^{3n-1}+t^{3n+1}-t^{6n-1}+t^{6n}-t^{6n+1}.
\]
In particular, these knots are distinct and chiral.
They are not torus knots, since comparison of the extremal degrees
with~\eqref{eq:poly-torusjones} would give integers $a,b\geq2$
satisfying
\[
 (a-1)(b-1)=6n-2,\qquad a+b=3n+4.
\]
Hence $(a-3)(b-3)=-2$, whose only solution with $a,b\geq2$,
up to exchanging $a$ and $b$, is $(a,b)=(2,5)$, which would force $n=1$.

Finally, $K_n$ has ordinary bridge number at most three,
since it is a closed three-strand braid.
Every knot in Corollary~\ref{cor:oneclassification} has bridge
number at least four, by Schubert's satellite inequality
(see~\cite[Section~1]{Owad}).
Thus Proposition~\ref{prop:basic} and
Corollary~\ref{cor:oneclassification} exclude signed values
zero and one, proving the claim.
\end{rem}

Adding the amphichirality assumption to the previous remark yields a surprising characterisation of $4_1$ in terms of $\tcn$:
\begin{thm}\label{thm:amphichiral-two}
The figure-eight knot is the only amphichiral knot satisfying
\[
 \tcn_+(K)=\tcn_-(K)=2.
\]
\end{thm}
\begin{proof}
The converse is Example~\ref{ex:figure-eight}.
Suppose that $K$ is amphichiral and $\tcn_+(K)=2$.
Then
\[
 \tau(K)=\sigma(K)=0,\qquad V_K(t)=V_K(t^{-1}),
\]
where $\sigma$ denotes the classical knot signature.
We will also use
\[
 V_K(-1)>0.
\]
Indeed, specialising the Jones and Conway skein relations gives
$V_K(-1)=\Delta_K(-1)$; for a genus-$g$ Seifert matrix $A$,
\[
 \Delta_K(-1)=(-1)^g\det(A+A^{\mathsf T}).
\]
Since $\sigma(K)=0$, the nonsingular matrix $A+A^{\mathsf T}$
has exactly $g$ negative eigenvalues, proving $\Delta_K(-1)>0$.

Choose an all-positive two-crossing diagram of $K$.
As argued before, its projection is neither supported on a disc nor nonprime. We may therefore use the three projection types
$2_1$, $2_2$ and $2_3$ of~\cite{AM}, as in Figure~\ref{fig:two_crossings_AM}.

For $2_1$, the knot is
\[
\cable_{3,\,3uv+1}\bigl(T(u,v)\bigr)
\]
for some primitive slope $(u,v)$.
If the companion is unknotted, then $K$ is a torus knot,
contradicting $\tcn_+(K)=2$.
Otherwise, uniqueness of the cable realisation
\cite[Lemma~2.7(2)]{BGH} would identify the companion with its
mirror if $K$ were amphichiral, which is impossible for a
(nontrivial) torus knot.

In the $2_2$ case, Lemma~\ref{lem:annularpattern} gives
\[
 K=D_+\bigl(T(u,v),uv\bigr).
\]
If the companion is nontrivial, the JSJ decomposition consists
of the Whitehead-link exterior and the torus-knot exterior.
Uniqueness of this satellite decomposition
\cite[Remark~2.8]{BGH} again forces the companion to be
amphichiral, a contradiction.
Thus $K=D_+(\bigcirc,w)$ for some $w\in\Z$.
For $w=0$ this is the unknot.
For $w\ne0$, Lemma~\ref{lem:annularjones} gives extremal
Jones degrees
\[
\bigl(\deg_{\min}V_K,\deg_{\max}V_K\bigr)
 =
 \begin{cases}
 (-2w,2),&w\geq1,\\
 (1,2-2w),&w\leq-1.
 \end{cases}
\]
Symmetry forces $w=1$, giving $K=4_1$.

It remains to consider the cellular case $2_3$.
Changing one positive crossing and removing the resulting
bigon yields a torus knot $J$.
By~\eqref{eq:poly-crossingnu}, $\tau(J)\in\{0,-1\}$.
Thus~\eqref{eq:poly-torusnu} gives
\[
 J\in\{\bigcirc,T(2,-3)\}.
\]

Suppose first that $J=T(2,-3)$.
Using the slope symmetries described after
Proposition~\ref{prop:poly-arithmetic}, take
$(P,Q)=(p+r,q+s)=(2,-3)$.
The determinant equation gives
\[
 -3p+2s=-5,
\]
so, for some $k\in\Z$,
\[
 (p,q,r,s)=(2k+1,-3k-2,1-2k,3k-1).
\]
Put $m=ps=6k^2+k-1$.
Theorem~\ref{thm:poly-jones} gives
\[
 V_K(t)
 =1+t^{-2}-t^{-3}
 +(1-t)t^{3m}V_{T(4k,-6k-1)}(t).
\]
For $k\ne0$, formula~\eqref{eq:poly-torusjones} shows that
the last term has minimum degree at least $-1$ and maximum
degree at least $7$.
Hence $V_K$ has minimum degree $-3$ and maximum degree at
least $7$, contradicting symmetry.
For $k=0$, the two smoothing curves have slopes $(1,-2)$
and $(1,-1)$.
Cutting along a meridian identifies the diagram with the
closure of
$\sigma_1^{-3}\sigma_1^2=\sigma_1^{-1}$,
so $K$ is unknotted.

Now suppose that $J=\bigcirc$.
Interchanging the two solid tori and reversing both smoothing
components if necessary, arrange that $P=p+r=1$.
Write
\[
 m=ps,\qquad a=p-r=2p-1,\qquad b=q-s,\qquad Q=q+s.
\]
The determinant equation gives
\[
 m=p(1-p)Q+p,\qquad ab=Q-4m+2,
\]
and Theorem~\ref{thm:poly-jones} becomes
\[
 V_K(t)=t+(1-t)t^{3m}V_{T(a,b)}(t).
\]

If $T(a,b)$ is unknotted, symmetry forces $m=0$.
Then $ps=0$ and $qr=-1$.
If $p=0$, the inner smoothing component bounds a meridian
disc whose interior is disjoint from the outer component
and from the band restoring the smoothed crossing.
The union of this disc and the band is a disc across which
the knot can be isotoped onto the outer component.
Since $|r|=1$, that component is unknotted.
The case $s=0$ is analogous, using a meridian disc in the
outer solid torus.

We may therefore assume that $|a|,|b|\geq2$, so
$p\notin\{0,1\}$.
The polynomial
\[
 C(t)=(1-t)t^{3m}V_{T(a,b)}(t)
\]
has breadth $|a|+|b|-1\geq4$.
Consequently, symmetry of $t+C(t)$ forces the extremal
degrees of $C$ to lie on either side of $1$ and to sum to
zero. Formula~\eqref{eq:poly-torusjones} therefore gives
\[
 Q=
 \begin{cases}
 -2m-2,&ab>0,\\
 -2m-4,&ab<0.
 \end{cases}
\]
Put $d=2p^2-2p-1$, which is positive for
$p\notin\{0,1\}$.

If $ab<0$, the degree equation also gives
$ab=-6m-2<0$, hence $m\geq0$.
On the other hand, substituting $Q=-2m-4$ into
$m=p(1-p)Q+p$ gives
\[
 m=-\frac{p(4p-3)}{d}<0,
\]
a contradiction.

If $ab>0$, the same substitution gives
\[
 m=-\frac{p(2p-1)}{d}.
\]
Since $\gcd(p,d)=1$, we have $d\mid(2p-1)$.
For $p\geq2$,
\[
 d-|2p-1|=2p(p-2),
\]
whereas for $p\leq-1$,
\[
 d-|2p-1|=2(p^2-1).
\]
It follows that $p=2$ or $p=-1$.

For $p=2$ we obtain
$(p,q,r,s)=(2,3,-1,-1)$.
Then Theorem~\ref{thm:poly-jones} implies
\[
 V_K(-1)
 =-1+2V_{T(3,4)}(-1)
 =-7,
\]
contradicting $V_K(-1)>0$.

Finally, $p=-1$ gives
$(p,q,r,s)=(-1,-1,2,1)$.
Interchanging the two solid tori changes this to
$(1,2,-1,-1)$.
Restoring the clasp gives the standard plumbing of a positive
and a negative Hopf band, whose boundary is $4_1$.
Thus this last case also gives the figure-eight knot.
\end{proof}

Recall that both alternatives in Proposition~\ref{prop:poly-geometric} give a signed crossing change
to a torus knot (trivial in the annular case). In particular, we have:
\begin{cor}\label{cor:poly-taus}
If $K$ is hyperbolic and $|\tau(K)-s(K)/2|\geq2$, then
$\tcn_\pm(K)\geq3$.
\end{cor}
\begin{proof}
For a two-crossing diagram, both
$\tau(K)-\tau(J)$ and $s(K)/2-s(J)/2$ belong to $\{0,\eps\}$.
Since $\tau(J)=s(J)/2$ for torus knots, their difference has
absolute value at most one.
\end{proof}

\begin{table}
\centering
\setlength{\captionindent}{0pt}
\caption{Bounds for $\tcn_\eps$ for knots up to eight crossings. Bold entries are exact
values; $[a,b]$ denotes a lower and upper bound. Stars mark amphichiral
knots.}
\label{tab:census}
\small
\renewcommand{\arraystretch}{1.08}
\setlength{\tabcolsep}{5pt}
\begin{minipage}[t]{0.48\linewidth}
\vspace{0pt}
\centering
\begin{tabular}{@{}lcc@{}}
\toprule
Knot & $\tcn_+$ & $\tcn_-$\\
\midrule
$3_{1}$ & $\mathbf{0}$ & $\mathbf{0}$ \\
$4_{1}^{\ast}$ & $\mathbf{2}$ & $\mathbf{2}$ \\
$5_{1}$ & $\mathbf{0}$ & $\mathbf{0}$ \\
$5_{2}$ & $\mathbf{2}$ & $[3,4]$ \\
$6_{1}$ & $[3,4]$ & $\mathbf{2}$ \\
$6_{2}$ & $[3,4]$ & $\mathbf{3}$ \\
$6_{3}^{\ast}$ & $[3,4]$ & $[3,4]$ \\
$7_{1}$ & $\mathbf{0}$ & $\mathbf{0}$ \\
$7_{2}$ & $\mathbf{2}$ & $[3,10]$ \\
$7_{3}$ & $\mathbf{3}$ & $[3,6]$ \\
$7_{4}$ & $[3,4]$ & $[3,10]$ \\
$7_{5}$ & $[3,4]$ & $[3,6]$ \\
$7_{6}$ & $[3,5]$ & $[3,9]$ \\
$7_{7}$ & $[3,8]$ & $[3,6]$ \\
$8_{1}$ & $[3,6]$ & $\mathbf{2}$ \\
$8_{2}$ & $[3,6]$ & $\mathbf{3}$ \\
$8_{3}^{\ast}$ & $[3,4]$ & $[3,4]$ \\
$8_{4}$ & $[3,5]$ & $[3,4]$ \\
\bottomrule
\end{tabular}
\end{minipage}\hfill
\begin{minipage}[t]{0.48\linewidth}
\vspace{0pt}
\centering
\begin{tabular}{@{}lcc@{}}
\toprule
Knot & $\tcn_+$ & $\tcn_-$\\
\midrule
$8_{5}$ & $[3,6]$ & $[3,7]$ \\
$8_{6}$ & $[3,6]$ & $[3,8]$ \\
$8_{7}$ & $[3,4]$ & $[3,6]$ \\
$8_{8}$ & $[3,8]$ & $[3,6]$ \\
$8_{9}^{\ast}$ & $[3,5]$ & $[3,5]$ \\
$8_{10}$ & $[3,6]$ & $[3,6]$ \\
$8_{11}$ & $[3,6]$ & $[3,8]$ \\
$8_{12}^{\ast}$ & $[3,8]$ & $[3,8]$ \\
$8_{13}$ & $[3,8]$ & $[3,6]$ \\
$8_{14}$ & $[3,6]$ & $[3,8]$ \\
$8_{15}$ & $[3,6]$ & $[3,11]$ \\
$8_{16}$ & $[3,8]$ & $[3,8]$ \\
$8_{17}^{\ast}$ & $[3,7]$ & $[3,7]$ \\
$8_{18}^{\ast}$ & $[3,8]$ & $[3,8]$ \\
$8_{19}$ & $\mathbf{0}$ & $\mathbf{0}$ \\
$8_{20}$ & $[3,6]$ & $\mathbf{3}$ \\
$8_{21}$ & $[3,4]$ & $[3,6]$ \\
\bottomrule
\end{tabular}
\end{minipage}
\end{table}

We conclude with the following questions:
\begin{question}
Is it possible to exhibit a family of knots $\{K_n\}_{n \ge 0}$ such that \[|\tcn_+ (K_n) - \tcn_-(K_n)|\] is unbounded? 
\end{question}
\begin{question}
For the standard Heegaard surface $\Sigma_g$ of genus $g\geq1$, define
$\tcn_\eps(K;\Sigma_g)$ by restricting to diagrams whose crossings all
have sign $\eps$. These
invariants are clearly finite and non-increasing in $g$. Moreover,
$\tcn_\eps(K;\Sigma_g)=0$ if and only if $g\geq h(K)$, where $h$ is
Morimoto's invariant~\cite{Morimoto}.
For each fixed sign $\eps\in\{\pm1\}$ and every integer $g\geq2$, does
there exist a knot $K$ with $h(K)=g$ such that
\[
 \tcn_\eps(K;\Sigma_1)>
 \tcn_\eps(K;\Sigma_2)>\cdots>
 \tcn_\eps(K;\Sigma_g)=0?
\]
\end{question}

\end{document}